\documentclass[reqno,12pt]{amsart}
\usepackage{graphicx,latexsym,amsfonts,amsbsy,color,subcaption,esint,mathtools,enumerate,nicefrac,bm}
\usepackage{amsmath,amssymb,amsthm,mathrsfs,dsfont}
\usepackage{hyperref}
\usepackage{booktabs}
\usepackage{multirow}
\usepackage[numbers,sort&compress]{natbib}
\hypersetup{
pdfauthor={Min Li, Yatao Li, Minghua Yang},
colorlinks=true,
linkcolor=blue,
filecolor=blue,
urlcolor=blue,
citecolor=blue,
}

\usepackage{tikz}
\usepackage{tabulary}
\usepackage{colortbl}
\usepackage{tzplot}
\usetikzlibrary{calc,angles,quotes,arrows.meta,intersections}
\usepackage{pgfplots}
\pgfplotsset{compat=1.17}
\usepackage{xcolor}

\usepackage{relsize}
\usepackage{caption}
\usepackage{float}
\usepackage{mathrsfs}
\restylefloat{table}

\usepackage{enumitem}
\setitemize{itemsep=0.4em}
\setenumerate{itemsep=0.5em}

\usepackage[T1]{fontenc}
\usepackage[top=1.1in, bottom=1in, left=1in, right=1in]{geometry}

\DeclareMathOperator{\RE}{Re}
\DeclareMathOperator{\IM}{Im}

\newtheorem{theo}{Theorem}[section]
\newtheorem{lemm}{Lemma}[section]
\newtheorem{prop}{Proposition}[section]

\newtheorem{rema}{Remark}[section]

\numberwithin{equation}{section}
\makeatletter
\renewcommand{\section}{\@startsection{section}{1}{\z@}%
  {2\baselineskip plus .4\baselineskip minus .2\baselineskip}%
  {.7\baselineskip}%
  {\normalfont\scshape\centering}}
\makeatother

\usepackage{times}
\usepackage{setspace}

\def\ep{\varepsilon}
\newcommand{\dd}{\,\mathrm{d}}

\newcommand{\ZZ}{\mathbb Z}

\newcommand{\RR}{\mathbb R}
\newcommand{\CC}{\mathbb C}
\newcommand{\cS}{\mathcal S}
\newcommand{\cY}{\mathcal Y}
\newcommand{\cT}{\mathcal T}
\newcommand{\cM}{\mathcal M}
\newcommand{\cC}{\mathcal C}
\newcommand{\jb}[1]{\langle #1\rangle}

\allowdisplaybreaks[1]
\begin{document}

\title[Nonrelativistic limit of the 3D cubic Klein--Gordon equation]{The nonrelativistic limit of the 3D cubic Klein--Gordon equation via the Schr\"odinger-wave approximation}

\author{Min Li}
\author{Yatao Li}
\author{Minghua Yang}

\address{School of Information Management and Mathematics, Jiangxi University of Finance and Economics, Nanchang 330032, China}
\email[Min Li]{limin@jxufe.edu.cn}
\email[Yatao Li]{liyatao@jxufe.edu.cn}
\email[Minghua Yang]{minghuayang@jxufe.edu.cn}

\date{}
\begin{abstract}
We prove a sharp error estimate for the Schr\"odinger-wave approximation to the three-dimensional defocusing cubic Klein-Gordon equation in the nonrelativistic limit.
The approximation error $r$ satisfies $\sup_{t\in\RR}\|r(t)\|_{L^2(\RR^3)}\le C\ep^2$, where $\ep$ is the inverse speed of light. This result extends Lei and Wu's two-dimensional estimate and matches the lower bound they proved in three dimensions. Our main innovation is to combine linear profile decomposition with the scattering theory of the limiting cubic NLS to obtain the required uniform global \(L^5_{t,x}\) estimate, rather than relying on energy-dependent Klein-Gordon scattering bounds.
For a class of smooth initial data, we also determine the leading term of the error on the fast time scale.
\end{abstract}
\maketitle

\noindent{Keywords:} nonlinear Klein--Gordon equation; nonrelativistic limit; Schr\"odinger--wave equation; uniform Strichartz estimates; profile decomposition; error estimate\\
{\it Mathematics Subject Classification}: 35Q55, 35L71, 35B25, 35B40, 35Q40


\section{Introduction}

\subsection{The nonrelativistic limit}
In this paper we consider the defocusing cubic nonlinear Klein--Gordon (NLKG) equation on $\RR^3$
\begin{equation}\label{eq:NLKG}
\left\{\begin{aligned}
&\ep^2 u_{tt}-\Delta u+\ep^{-2}u+u^3=0, && (t,x)\in\RR\times\RR^3,\\
&(u,u_t)|_{t=0}=(u_0,\ep^{-2}u_1), && x\in\RR^3,
\end{aligned}\right.
\end{equation}
where $u$ is real valued and $0<\ep\le1$. The parameter $\ep$ is proportional to the inverse of the speed of light, so the limit $\ep\to0$ is the nonrelativistic limit. The factor $\ep^{-2}$ in the initial velocity is the natural normalization: solutions oscillate in time at the frequency $\ep^{-2}$, which corresponds to the rest energy, and the initial velocity has the same size as this oscillation.

Put $\theta=t/\ep^2$ and
\begin{equation}\label{eq:ops}
L_\ep=\ep^2\partial_t^2-\Delta+\ep^{-2},\qquad B_\ep=\ep^2\partial_t^2+2i\partial_t-\Delta .
\end{equation}
A direct computation gives $L_\ep(e^{i\theta}b)=e^{i\theta}B_\ep b$. If we insert the ansatz $u\approx e^{i\theta}v+e^{-i\theta}\bar v$ into \eqref{eq:NLKG} and keep only the terms with phase $e^{\pm i\theta}$ in $u^3=e^{3i\theta}v^3+3e^{i\theta}|v|^2v+\text{c.c.}$, we obtain the \emph{Schr\"odinger--wave equation}
\begin{equation}\label{eq:SW}
\left\{\begin{aligned}
&\ep^2 v_{tt}+2i v_t-\Delta v+3|v|^2v=0, && (t,x)\in\RR\times\RR^3,\\
&(v,v_t)|_{t=0}=(a,v_1),\qquad a=\tfrac12(u_0-iu_1), && x\in\RR^3,
\end{aligned}\right.
\end{equation}
where $v$ is complex valued. If the term $\ep^2v_{tt}$ is dropped as well, we obtain the defocusing cubic nonlinear Schr\"odinger (NLS) equation $2iv_t-\Delta v+3|v|^2v=0$. The choice of $a$ ensures that $2\RE(e^{i\theta}v)$ has the same position as $u$ at $t=0$, and the same velocity up to the term $2\RE v_1$. The velocity $v_1$ of the profile is a free parameter. Let
\begin{equation}\label{eq:r}
r=u-2\RE\big(e^{it/\ep^2}v\big).
\end{equation}
Then $(r,r_t)(0)=(0,-2\RE v_1)$. In the natural energy norm of \eqref{eq:NLKG}, which carries the weight $\ep^2$ on the velocity, the initial error has size $\ep^2$. Thus $O(\ep^2)$ is the best order one can expect for $r$ in $L^2$.

The main question of this paper is whether this order holds uniformly for all times in three dimensions, with constants that depend only on the size of the data.

\subsection{Previous results}
The nonrelativistic limit of the Klein--Gordon equation has a long history. Schoene \cite{sch} and Najman \cite{naj} studied the convergence of solutions on bounded time intervals, and Tsutsumi \cite{tsu} treated nonlinear equations in two space dimensions. Machihara, Nakanishi and Ozawa \cite{mno} proved convergence in the energy space to solutions of NLS. A key tool in their work is a family of Strichartz estimates for the Klein--Gordon group with constants uniform in the speed of light. Masmoudi and Nakanishi \cite{mn02} showed that for complex data the limit is a coupled system of nonlinear Schr\"odinger equations. The nonrelativistic limits of the Klein--Gordon--Zakharov and Maxwell--Klein--Gordon systems were studied in \cite{mn05,bms}. Nakanishi \cite{nak02} studied the nonrelativistic limit of the scattering theory. Using uniform Strichartz estimates, compactness and the NLS limit, he obtained global spacetime bounds uniform in the speed of light for data converging in the energy space, and convergence of the scattering operators. Theorem~\ref{thm:profile} below is related to this work, and we discuss the relation after its statement.

For a fixed $\ep$, the global theory of \eqref{eq:NLKG} is classical. Global existence and scattering for defocusing NLKG go back to Morawetz and Strauss \cite{ms}, Brenner \cite{br} and Ginibre and Velo \cite{gv85kg,gv89kg}. Nakanishi \cite{nak99,nak01} treated the energy space in low dimensions, and Killip, Stovall and Vi\c{s}an \cite{ksv} proved scattering for the cubic equation in two dimensions, using large-scale NLS profiles. For the defocusing cubic NLS on $\RR^3$, scattering in the energy space goes back to Ginibre and Velo \cite{gv85nls} and Lin and Strauss \cite{ls}. The interaction Morawetz estimate of Colliander, Keel, Staffilani, Takaoka and Tao \cite{ckstt04,ckstt08} gives a simple global spacetime bound in terms of mass and energy; see also Planchon and Vega \cite{pv} and Tao, Vi\c{s}an and Zhang \cite{tvz}. General references are the monographs \cite{caz,tao,ns}. The linear estimates we use are the Strichartz estimates \cite{str,gv95,kt} and the Christ--Kiselev lemma \cite{ck}. Profile decompositions for Strichartz estimates were developed by Bahouri and G\'erard \cite{bg} and Keraani \cite{ker}. They became a central tool through the concentration-compactness method of Kenig and Merle \cite{km}, and were applied to the Klein--Gordon equation by Ibrahim, Masmoudi and Nakanishi \cite{imn} and by Killip, Stovall and Vi\c{s}an \cite{ksv}.

Quantitative error estimates were first motivated by numerical analysis. In the nonrelativistic regime, standard schemes must resolve the oscillation at frequency $\ep^{-2}$. This led to asymptotic-preserving and uniformly accurate methods \cite{bd,fs,bcz,bz16,bz19}, whose design depends on the size of the modulation error. Bao, Lu and Zhang \cite{blz} proved on $\RR^3$ that, for smooth data, the error against the first-order NLS approximation is bounded by $C(1+t)\ep^2$ up to times of order $\ep^{-1}$. Lu and Huang \cite{lh} obtained polynomial-in-time bounds in two dimensions on long time intervals, using methods from geometric optics \cite{luz}. Optimal rates for the Klein--Gordon--Zakharov and Klein--Gordon--Schr\"odinger systems were obtained in \cite{lzkgz,blzh,lzkgs}. In particular, Lu and Zheng \cite{lzkgs} proved an error bound of order $\ep^2$, uniform for $t\ge0$, for the Klein--Gordon--Schr\"odinger system in dimensions $d\ge4$.

Our work starts from the paper of Lei and Wu \cite{lw}. For the defocusing cubic equation in two dimensions with the Schr\"odinger--wave profile \eqref{eq:SW}, they proved
\[
\sup_{t\in\RR}\|r(t)\|_{L^2(\RR^2)}\le C\ep^2
\]
for $H^2$ data \cite[Theorem 1.1]{lw}, and they proved that this rate is sharp for some smooth data in dimensions two and three \cite[Theorem 1.4]{lw}. For the NLS profile, in two and three dimensions, they obtained the bound $C(\ep^2+(\ep^2t)^{\alpha/4})$ for $H^\alpha$ data with $2\le\alpha\le4$ \cite[Theorem 1.5]{lw}, and they also compared the Schr\"odinger--wave and NLS profiles \cite[Theorem 1.6]{lw}. In \cite[Remark 1.3]{lw} they point out that the uniform estimate for the Schr\"odinger--wave profile is open in three dimensions, since their spacetime bound for the profile relies on the energy, which is not uniformly bounded in $\ep$ when $d=3$. Shen, Wang and Zheng \cite{swz} introduced a higher-order expansion containing the third harmonic $\frac{\ep^2}{8}e^{3i\theta}v^3$. They proved the bound $C(\ep^4+(\ep^2t)^{\alpha/4})$ for $H^\alpha$ data with $4\le\alpha\le8$. Jia and Yang \cite{jy} treated complex Klein--Gordon data with the coupled NLS system of \cite{mn02}, in two and three dimensions. All of these bounds in three dimensions grow in time or hold only on long but finite intervals. Combining them with the triangle inequality does not remove the time growth. The justification of modulation equations by error estimates also has a long tradition in applied analysis; see for example Kirrmann, Schneider and Mielke \cite{ksm}.

\subsection{Main results}
Throughout, solutions of \eqref{eq:NLKG} and \eqref{eq:SW} are the global energy solutions given by Lemma~\ref{lem:cauchy} below. The first main result answers the question raised in \cite[Remark 1.3]{lw}.

\begin{theo}[Uniform quadratic error]\label{thm:main}
Let $M>0$. There exist $C_M<\infty$ and $\ep_M\in(0,1]$ with the following property. Let $u_0,u_1\in H^2(\RR^3;\RR)$ and $v_1\in L^2(\RR^3;\CC)$ satisfy
\begin{equation}\label{eq:data}
\|u_0\|_{H^2}+\|u_1\|_{H^2}+\|v_1\|_{L^2}\le M,
\end{equation}
let $0<\ep\le1$, and let $u$ and $v$ be the solutions of \eqref{eq:NLKG} and \eqref{eq:SW}. Then the error $r$ defined in \eqref{eq:r} satisfies
\begin{equation}\label{eq:main}
\sup_{t\in\RR}\|r(t)\|_{L^2(\RR^3)}\le C_M\ep^2 .
\end{equation}
If, in addition, $0<\ep\le\ep_M$, then
\begin{equation}\label{eq:main-st}
\|r\|_{L^{10/3}(\RR\times\RR^3)}\le C_M\ep^2 .
\end{equation}
\end{theo}

\begin{rema}\label{rem:main}
(i) The constants depend only on $M$. In particular, the data may change with $\ep$, as long as they stay in the ball \eqref{eq:data}. We assume no radial symmetry, smallness, spatial localization or compatibility between $a$ and $v_1$.

(ii) Since $(r,r_t)(0)=(0,-2\RE v_1)$, the error starts at size $\ep^2$ in the energy norm, and Theorem~\ref{thm:main} shows that it keeps this size for all times. The velocity $v_1$ is only assumed to be in $L^2$, which is the regularity of the energy space of \eqref{eq:SW}.

(iii) In two dimensions the estimate \eqref{eq:main} is \cite[Theorem 1.1]{lw}. The new ingredient in three dimensions is a uniform spacetime bound for the profile, stated in Theorem~\ref{thm:profile}. Since Theorem~\ref{thm:profile} is proved by contradiction, our proof gives no explicit value of $\ep_M$. We do not address the sharpness of the regularity assumption $H^2$.
\end{rema}

In three dimensions the rescaled energy of the profile is of size $\ep^{-1}$; see \eqref{eq:energy-scaling} below. The second result shows that the profile with zero initial velocity nevertheless satisfies global spacetime bounds that are uniform in $\ep$. We write $\jb{\nabla}=(1-\Delta)^{1/2}$.

\begin{theo}[Uniform bounds for the zero-velocity profile]\label{thm:profile}
Let $M>0$. There exist $K_M<\infty$ and $\ep_*(M)\in(0,1]$ with the following property. Let $a\in H^2(\RR^3;\CC)$ with $\|a\|_{H^2}\le M$, let $0<\ep\le\ep_*(M)$, and let $h$ be the solution of
\begin{equation}\label{eq:h}
\ep^2h_{tt}+2ih_t-\Delta h+3|h|^2h=0,\qquad (h,h_t)|_{t=0}=(a,0).
\end{equation}
Then
\begin{equation}\label{eq:profile-bound}
\|h\|_{L^5_{t,x}}+\|\jb{\nabla}h\|_{L^{10/3}_{t,x}}+\|h_t\|_{L^{10/3}_{t,x}}
+\sup_{t\in\RR}\big(\|h(t)\|_{H^{3/2}}+\|h_t(t)\|_{L^2}\big)\le K_M,
\end{equation}
where all spacetime norms are taken over $\RR\times\RR^3$. Moreover, for every $10/3\le p<\infty$ there is $K_{M,p}<\infty$ with $\|h\|_{L^p_{t,x}}\le K_{M,p}$.
\end{theo}

\begin{rema}
Nakanishi \cite{nak02} obtained uniform global spacetime bounds for NLKG solutions with data converging in the energy space. Theorem~\ref{thm:profile} differs from this in two ways. First, the bound is uniform over a bounded set of data, not along a convergent sequence. This is what Theorem~\ref{thm:main} requires, since a bounded family can concentrate and refocus at times tending to infinity. Second, the proof does not use the scattering theory of the Klein--Gordon equation, and therefore it does not need scattering bounds that are uniform at rescaled energies of size $\ep^{-1}$. We only compare \emph{forced linear} Klein--Gordon propagators with the Schr\"odinger group, and all nonlinear information comes from the limiting NLS. The zero initial velocity is essential in \eqref{eq:profile-bound}. It gives $\ep^2h_{tt}(0)=\Delta a-3|a|^2a$, which is bounded in $L^2$, and this yields the uniform control of $h_t$.
\end{rema}

The last result identifies the leading term of the error for fixed smooth data. It shows that a fixed triple with $v_1=0$ already attains the order $\ep^2$ in \eqref{eq:main}.

\begin{theo}[Leading term of the error]\label{thm:sharp}
Let $a$ be a nonzero real Schwartz function, and take $(u_0,u_1,v_1)=(2a,0,0)$. Then for every $T>0$,
\begin{equation}\label{eq:sharp}
\ep^{-2}\,r(\ep^2\tau)\longrightarrow\frac{a^3}{4}\big(\cos(3\tau)-\cos\tau\big)\quad\text{in } C([0,T];L^2(\RR^3))\quad\text{as }\ep\to0 .
\end{equation}
In particular, $\ep^{-2}\|r(\pi\ep^2/3)\|_{L^2}\to\frac38\|a^3\|_{L^2}>0$.
\end{theo}

\begin{rema}
A lower bound of order $\ep^2$ for some smooth data is already contained in \cite[Theorem 1.4]{lw}. Theorem~\ref{thm:sharp} gives the explicit profile of the error on the fast time scale. Scaling the amplitude of $a$ places the example in any ball \eqref{eq:data}. Together with Theorem~\ref{thm:main}, this shows that for such data the normalized error $\ep^{-2}\sup_t\|r(t)\|_{L^2}$ stays bounded and does not tend to zero.
\end{rema}

\subsection{The difficulty in three dimensions and the strategy}
We first explain why the argument of \cite{lw} does not extend directly. Put $\tilde h(s,y)=\ep v(\ep^2s,\ep y)$ and $\tilde z=e^{is}\tilde h$. Then $\tilde z$ solves the unit-mass Klein--Gordon equation $\tilde z_{ss}-\Delta_y\tilde z+\tilde z+3|\tilde z|^2\tilde z=0$. In dimension $d$, twice its energy equals
\begin{equation}\label{eq:energy-scaling}
\ep^{2-d}\Big(\|a\|_{L^2}^2+\|ia+\ep^2v_1\|_{L^2}^2\Big)+\ep^{4-d}\Big(\|\nabla a\|_{L^2}^2+\tfrac32\|a\|_{L^4}^4\Big).
\end{equation}
For $d=2$ this quantity is bounded on bounded sets of data. For $d=3$ and fixed $a\neq0$ its leading term is $2\ep^{-1}\|a\|_{L^2}^2$, which diverges. A global spacetime bound that depends on the energy in an unspecified way, as in the scattering theory of NLKG, therefore gives no uniform constant. The energy identity for \eqref{eq:SW} itself, obtained by pairing the equation with $v_t$, controls $\ep\|v_t\|_{L^2}$, $\|\nabla v\|_{L^2}$ and $\|v\|_{L^4}$, but not $\|v_t\|_{L^2}$. In three dimensions we have $\|\tilde h\|_{L^5_{s,y}}=\|v\|_{L^5_{t,x}}$, while the $L^2$ error corresponding to \eqref{eq:main} is $O(\ep^{3/2})$ in the rescaled variables. For this reason we work in the physical variables throughout.

The proof has three steps.

\emph{Step 1: a uniform spacetime bound (Section~\ref{sec:uniform}).} We prove Theorem~\ref{thm:profile} by contradiction. Given a bounded sequence of data and $\ep_n\to0$, a linear profile decomposition with respect to the Klein--Gordon groups (Lemma~\ref{lem:extract}) splits the data into finitely many profiles and a remainder that is small in $L^5_{t,x}$. In the limit, each profile evolves by the defocusing cubic NLS with a matching time that may be infinite (Lemma~\ref{lem:nls}). The NLS solutions satisfy global spacetime bounds that are linear in the norm of the profile. We do not construct nonlinear Klein--Gordon profiles. Instead, we solve the \emph{forced linear} equation $B_{\ep_n}b_n=-G_n$ with the exact initial data, where $G_n$ is the sum of the translated NLS nonlinearities. This approximate solution has a small defect $F(b_n)-G_n$, and a stability lemma (Lemma~\ref{lem:lift}) transfers its bounds to the exact profile. A key point is that all constants in this argument are independent of the number of profiles. This allows us to choose the tolerance of the decomposition before the profiles are extracted.

\emph{Step 2: the time derivative and a corrector (Section~\ref{sec:corrector}).} We set the velocity of the profile to zero. Then the time derivative $q=h_t$ solves a linearized equation with data bounded in the energy norm, and the bound from Step 1 gives uniform control of $q$ (Lemma~\ref{lem:reg}). With this control, the third-harmonic corrector $\frac{\ep^2}{4}\RE(e^{3i\theta}h^3)$ reduces the defect of the real wave to $O(\ep^2)$ in $L^{10/7}_{t,x}$ (Lemma~\ref{lem:corrector}). In this computation the equation eliminates the second time derivative of $h$.

\emph{Step 3: stability at size $\ep^2$ (Section~\ref{sec:stability}).} The space $X$ defined in \eqref{eq:Xnorm} contains the weighted norm $\ep^{1/4}\|\cdot\|_{L^4_{t,x}}$. With it, the cubic term of the difference equation costs only $\ep^{-1}$, and a perturbation of size $\ep^2$ can be closed without any global bound on the exact solution (Lemma~\ref{lem:stab}). We apply this twice: to the real wave against the corrected profile, and to the profile with an arbitrary velocity $v_1\in L^2$ against the zero-velocity profile.

\subsection{Organization}
Section~\ref{sec:prelim} collects notation, the Cauchy theory at fixed $\ep$, uniform Strichartz estimates and product estimates. Section~\ref{sec:nls} studies the free and forced propagators, the limiting NLS and the convergence of the propagators as $\ep\to0$. Section~\ref{sec:uniform} proves the uniform spacetime bound, and Section~\ref{sec:corrector} establishes the regularity of the profile, completes the proof of Theorem~\ref{thm:profile} and proves the corrector estimate. Section~\ref{sec:stability} proves the stability lemma and Theorem~\ref{thm:main}. Section~\ref{sec:sharp} proves Theorem~\ref{thm:sharp} and contains some concluding remarks.

\section{Preliminaries}\label{sec:prelim}

\subsection{Notation}
For a function of $x$, or a function evaluated at a fixed time, $\|\cdot\|_p$ denotes the norm of $L^p(\RR^3)$. For a spacetime function in a spacetime estimate, $\|\cdot\|_p$ denotes the norm of $L^p_{t,x}$ on the relevant time interval. Expressions containing $\nabla b$ stand for the sum over the three components. Constants without subscripts are absolute. A subscript, as in $C_M$, indicates the only quantities on which a constant depends, and its value may change from line to line. We write $X\lesssim Y$ if $X\le CY$ with an absolute constant $C$.

Besides \eqref{eq:ops}, we use
\begin{equation}\label{eq:A}
A=A_\ep=(1-\ep^2\Delta)^{1/2},\qquad F(b)=3|b|^2b,\qquad \theta=t/\ep^2 .
\end{equation}
In particular, $e^{i\theta}v$ solves the complex defocusing Klein--Gordon equation $L_\ep z+3|z|^2z=0$ whenever $v$ solves \eqref{eq:SW}. Since $A\ge1$, the operators $A^{-1/2}$ and $A^{-1}$ have norm at most one on every $H^s$, and $\|A^{1/2}f\|_2\le\|f\|_{H^{1/2}}$ for $0<\ep\le1$.

On an interval $I\subset\RR$ we use the spacetime norms
\[
Q(I)=L^{10/3}_{t,x}(I\times\RR^3),\qquad N(I)=L^{10/7}_{t,x}(I\times\RR^3),\qquad Z(I)=L^5_{t,x}(I\times\RR^3),
\]
and omit $I$ when $I=\RR$. We write $\|G\|_{N^1}=\|G\|_N+\|\nabla G\|_N$ and $\|b\|_{Q^1}=\|b\|_Q+\|\nabla b\|_Q$. On the Klein--Gordon scale we define
\begin{equation}\label{eq:Xnorm}
\begin{aligned}
D_\ep(b;t)&=\|A^{1/2}b(t)\|_2+\ep^2\|A^{-1/2}b_t(t)\|_2,\\
\|b\|_{X(I)}&=\sup_{t\in I}D_\ep(b;t)+\|b\|_{Q(I)}+\ep^{1/4}\|b\|_{L^4_{t,x}(I)}.
\end{aligned}
\end{equation}
On intersections of normed spaces we always use the sum of the norms, and we set
\[
\cS^1=L^\infty_tH^1_x\cap L^{10/3}_tW^{1,10/3}_x,\qquad \cY=Q\cap Z .
\]

\subsection{\texorpdfstring{The Cauchy problem at fixed $\ep$}{The Cauchy problem at fixed epsilon}}
For $\lambda>0$, the energy of a real or complex solution of $L_\ep z+\lambda|z|^2z=0$ is
\begin{equation}\label{eq:energy}
E_{\lambda,\ep}(z)=\ep^2\|z_t\|_2^2+\|\nabla z\|_2^2+\ep^{-2}\|z\|_2^2+\tfrac{\lambda}{2}\|z\|_4^4 .
\end{equation}

\begin{lemm}[Cauchy theory at fixed $\ep$]\label{lem:cauchy}
Fix $\ep\in(0,1]$ and $\lambda>0$. For every $(z_0,z_1)\in H^1(\RR^3)\times L^2(\RR^3)$, real or complex, there is a unique global solution
\[
z\in C(\RR;H^1)\cap C^1(\RR;L^2)
\]
of $L_\ep z+\lambda|z|^2z=0$ with $(z,z_t)(0)=(z_0,z_1)$, and $E_{\lambda,\ep}(z(t))$ is independent of $t$. If $(z_0,z_1)\in H^2\times H^1$, then $z\in C(\RR;H^2)\cap C^1(\RR;H^1)\cap C^2(\RR;L^2)$. Through the identity $L_\ep(e^{i\theta}b)=e^{i\theta}B_\ep b$, the same statements hold for \eqref{eq:SW}.
\end{lemm}

\begin{proof}
For fixed $\ep$ and $\lambda$, the embedding $H^1\hookrightarrow L^6$ gives
\[
  \big\||z|^2z-|w|^2w\big\|_2 \lesssim \big(\|z\|_{H^1}^2+\|w\|_{H^1}^2\big)\|z-w\|_{H^1}.
\]
The linear energy estimate and a contraction argument therefore give a unique local solution in
$C_tH^1\cap C^1_tL^2$. The lifespan depends only on the $H^1\times L^2$ norm of the data.

For smooth solutions, taking the real part of the $L^2$ pairing with $z_t$ gives
\[
  \frac{\dd}{\dd t}E_{\lambda,\ep}(z(t)) =2\RE\int_{\RR^3}\big(L_\ep z+\lambda|z|^2z\big)\overline{z_t}\dd x=0 .
\]
Approximation and continuous dependence extend this identity to energy data.
Since \eqref{eq:energy} controls the $H^1\times L^2$ norm, the solution extends globally.

For $H^2\times H^1$ data we differentiate in space and use
\[
  \|\nabla(|z|^2z)\|_2 \lesssim\|z\|_6^2\|\nabla z\|_6 \lesssim\|z\|_{H^1}^2\|z\|_{H^2}.
\]
The energy estimate for $\nabla z$ and Gronwall's inequality give persistence of
$H^2\times H^1$ regularity on every bounded interval. The equation then gives
$z_{tt}\in C(\RR;L^2)$. Sobolev product estimates give higher regularity for
smooth data, with constants depending on $\ep$.
\end{proof}

\subsection{Uniform Strichartz estimates}
The following estimate is a form of the uniform Strichartz estimates of Machihara, Nakanishi and Ozawa \cite{mno}. We include the proof to make the dependence on $\ep$ explicit and to include the weighted $L^4$ norm.

\begin{lemm}[Uniform linear estimate]\label{lem:strichartz}
Let $P$ be either $L_\ep$ or $B_\ep$, let $I$ be an interval, $t_0\in I$, and suppose $Pb=G_1+G_2$ on $I$. Then
\begin{equation}\label{eq:strichartz}
\|b\|_{X(I)}\le C\Big(D_\ep(b;t_0)+\|G_1\|_{N(I)}+\ep^{-1/4}\|G_2\|_{L^{4/3}_{t,x}(I)}\Big),
\end{equation}
where $C$ is independent of $\ep\in(0,1]$, $I$ and $t_0$. The estimate holds in both time directions and commutes with spatial derivatives.
\end{lemm}

\begin{proof}
\emph{Step 1. Dispersion for the unit-mass group.}
Write $\omega=\jb{\nabla}$. Our first goal is to prove, for $p\in\{10/3,4\}$ and either sign,
\begin{equation}\label{eq:unit-strichartz}
  \|e^{\pm it\omega}f\|_{L^p_{t,x}(\RR\times\RR^3)} \lesssim\|\omega^{1/2}f\|_2 .
\end{equation}
Choose a smooth real radial cutoff $\chi$ supported in $1/2\le|\xi|\le2$ with
$\sum_{R\in2^{\ZZ}}\chi(\xi/R)=1$ for $\xi\ne0$.
Let $P_R$ be the Fourier multiplier with symbol $\chi(\xi/R)$. The kernel of $e^{it\omega}P_R$ is
\[
  K_R(t,x)=(2\pi)^{-3}\int_{\RR^3}
  e^{it\jb{\xi}+ix\cdot\xi}\chi(\xi/R)\dd\xi .
\]
The two decay scales are given by
\[
  b_R=(1+R^2)^{1/2},\qquad l=\frac{|t|R^2}{b_R},\qquad
  k=\frac{|t|R^2}{b_R^3}.
\]
We claim that
\[
  |K_R(t,x)|\lesssim R^3(1+l)^{-1}(1+k)^{-1/2}.
\]
For $l\le1$ the support volume suffices since $k\le l$.
For $l>1$ we rescale $\xi=R\eta$. The phase becomes
\[
  \phi(\eta)=t(1+R^2|\eta|^2)^{1/2}+Rx\cdot\eta .
\]
On the support of $\chi$, the gradient of the first term has size comparable to $l$
and its higher derivatives are $O(l)$.

If $R|x|\le cl$ for a sufficiently small absolute $c$, then $|\nabla\phi|\ge c'l$.
Two integrations by parts give $CR^3l^{-2}$, which suffices since $k\le l$.

If $R|x|>cl$, integration over the spheres $|\eta|=\rho$ gives
\[
  \int_{\mathbb S^2}e^{iR\rho x\cdot\sigma}\dd\sigma =4\pi\frac{\sin(R\rho|x|)}{R\rho|x|}.
\]
This contributes a factor $O(l^{-1})$. The remaining radial phases satisfy
\[
  \phi_\pm(\rho)=t(1+R^2\rho^2)^{1/2}\pm R\rho|x|,
  \qquad
  |\phi_\pm''(\rho)|=\frac{|t|R^2}{(1+R^2\rho^2)^{3/2}}\asymp k .
\]
The van der Corput lemma \cite[Chapter VIII]{ste} and the trivial bound give
the remaining factor $C\min(1,k^{-1/2})$, proving the claim.

\smallskip
\noindent\emph{Step 2. The two spacetime exponents.}
Bounding the decay factor above by $l^{-1}k^{-1/2}$ and by $l^{-1}$ in turn gives
\[
  |K_R(t,x)|\lesssim
  \min\big\{b_R^{5/2}|t|^{-3/2},\,b_R^2|t|^{-1}\big\}.
\]
The same bounds hold with $\chi$ replaced by $\chi^2$.
Interpolating each with the $L^2$ bound, we obtain
\[
  \begin{aligned}
    \|e^{it\omega}P_R^2\|_{L^{10/7}\to L^{10/3}}&\lesssim b_R|t|^{-3/5},\\
    \|e^{it\omega}P_R^2\|_{L^{4/3}\to L^4}&\lesssim b_R|t|^{-1/2}.
  \end{aligned}
\]
In both cases the decay is $|t|^{-2/p}$. The one-dimensional Hardy--Littlewood--Sobolev
inequality and the $TT^*$ argument yield
\[
  \|e^{it\omega}P_Rf\|_{L^p_{t,x}}\lesssim b_R^{1/2}\|f\|_2 .
\]
On the support of the multiplier, $b_R$ is comparable to $\jb{\xi}$.
The Littlewood--Paley square function estimate and Minkowski's inequality for $p\ge2$
therefore give \eqref{eq:unit-strichartz} after summation over $R$.
For the Schr\"odinger group, the same argument with decay $C|t|^{-3/2}$ gives
$\|e^{-it\Delta/2}f\|_Q\lesssim\|f\|_2$ \cite{str,kt}.

\smallskip
\noindent\emph{Step 3. The inhomogeneous estimate.}
Compose $f\mapsto e^{\pm it\omega}\omega^{-1/2}f$ with its adjoint, choosing the
two exponents in \eqref{eq:unit-strichartz} independently. For $p,q\in\{10/3,4\}$,
\[
  \left\|\int_{\RR}e^{\pm i(t-s)\omega}\omega^{-1}G(s)\dd s\right\|_{L^p_{t,x}} \lesssim\|G\|_{L^{q'}_{t,x}} .
\]
Since $q'<p$, the Christ--Kiselev lemma \cite{ck} allows restriction to either $s<t$ or $s>t$.

For the energy norm we use duality in \eqref{eq:unit-strichartz}, cutting off the input
at the fixed time $t$. The same argument controls the time derivative since
\[
  \partial_t\big[\omega^{-1}\sin((t-s)\omega)\big]=\cos((t-s)\omega).
\]
The explicit homogeneous solution formula now gives \eqref{eq:strichartz} for
$\partial_t^2-\Delta+1$ at $\ep=1$. The Schr\"odinger argument likewise gives the
inhomogeneous estimate from $N$ into $Q\cap L^\infty_tL^2_x$.

\smallskip
\noindent\emph{Step 4. Scaling and modulation.}
For $P=L_\ep$, set $Y(s,y)=\ep\,b(\ep^2s,\ep y)$. Then
\[
  Y_{ss}-\Delta_yY+Y=\ep^3(G_1+G_2)(\ep^2s,\ep y).
\]
On the corresponding time intervals, a change of variables gives
\[
  \begin{aligned}
    D_1(Y;s)&=\ep^{-1/2}D_\ep(b;\ep^2s),\\
    \|Y\|_Q&=\ep^{-1/2}\|b\|_Q,\qquad
    \|Y\|_{L^4}=\ep^{-1/4}\|b\|_{L^4},\\
    \|\ep^3G_1(\ep^2s,\ep y)\|_{L^{10/7}_{s,y}}&=\ep^{-1/2}\|G_1\|_N,\\
    \|\ep^3G_2(\ep^2s,\ep y)\|_{L^{4/3}_{s,y}}&=\ep^{-3/4}\|G_2\|_{L^{4/3}} .
  \end{aligned}
\]
Multiplying the unit-mass estimate by $\ep^{1/2}$ gives \eqref{eq:strichartz}.

For $P=B_\ep$ we apply the preceding estimate to $e^{i\theta}b$. Indeed,
\[
  L_\ep(e^{i\theta}b)=e^{i\theta}B_\ep b,\qquad
  (e^{i\theta}b)_t=e^{i\theta}(b_t+i\ep^{-2}b).
\]
The spacetime norms are invariant under this modulation, and
$\|A^{-1/2}b\|_2\le\|A^{1/2}b\|_2$ gives
\[
  \tfrac12D_\ep(b;t)\le D_\ep(e^{i\theta}b;t)\le2D_\ep(b;t).
  \qedhere
\]
\end{proof}

\subsection{Interpolation and product estimates}

\begin{lemm}\label{lem:products}
On every interval,
\begin{equation}\label{eq:interp}
\|b\|_Z\le C\|b\|_{L^\infty_tL^6_x}^{1/3}\|b\|_Q^{1/2}\|\nabla b\|_Q^{1/6}.
\end{equation}
Moreover,
\begin{equation}\label{eq:products}
\begin{aligned}
\|F(b)\|_{N^1}&\lesssim\|b\|_Z^2\|b\|_{Q^1},\\
\|F(b)-F(c)\|_N&\lesssim(\|b\|_Z+\|c\|_Z)^2\|b-c\|_Q,\\
\|F(b)-F(c)\|_N&\lesssim(\|b\|_Z+\|c\|_Z)(\|b\|_Q+\|c\|_Q)\|b-c\|_Z,
\end{aligned}
\end{equation}
and, with $\Lambda=\|b\|_Z+\|c\|_Z$ and $H=\|b\|_{Q^1}+\|c\|_{Q^1}$,
\begin{equation}\label{eq:diff-products}
\|F(b)-F(c)\|_{N^1}\lesssim\Lambda^2\|b-c\|_{Q^1}+\Lambda H\|b-c\|_Z .
\end{equation}
\end{lemm}

\begin{proof}
At each fixed time, H\"older's inequality and the Gagliardo--Nirenberg inequality give
\[
  \begin{aligned}
    \|b\|_5&\le\|b\|_6^{1/3}\|b\|_{60/13}^{2/3},\\
    \|b\|_{60/13}&\lesssim\|b\|_{10/3}^{3/4}\|\nabla b\|_{10/3}^{1/4}.
  \end{aligned}
\]
Combining these inequalities and raising to the fifth power yields
\[
  \|b(t)\|_5^5\lesssim\|b\|_{L^\infty_tL^6_x}^{5/3}
  \|b(t)\|_{10/3}^{5/2}\|\nabla b(t)\|_{10/3}^{5/6}.
\]
H\"older's inequality in time with exponents $4/3$ and $4$ gives \eqref{eq:interp}.

For the cubic terms we use the product rule and the pointwise bound
\[
  |F(b)-F(c)|\lesssim (|b|^2+|c|^2)|b-c|.
\]
Since $\tfrac{7}{10}=\tfrac15+\tfrac15+\tfrac{3}{10}$, we may place any one of the
three factors in $Q$ and the other two in $Z$. Placing $b-c$ first in $Q$ and then
in $Z$ gives the two difference estimates in \eqref{eq:products}.

For \eqref{eq:diff-products}, we distinguish the two ways a derivative can fall on the factors.
\[
  \begin{aligned}
    |\nabla(F(b)-F(c))| &\lesssim (|b|^2+|c|^2)|\nabla(b-c)|\\
    &\quad+(|b|+|c|)(|\nabla b|+|\nabla c|)|b-c|.
  \end{aligned}
\]
Putting each differentiated factor in $Q$ gives the two terms on the right of \eqref{eq:diff-products}.
\end{proof}

\section{Propagators and the limiting Schr\"odinger equation}\label{sec:nls}

\subsection{Free and forced propagators}
On $e^{i\mu t+ix\cdot\xi}$ the operator $B_\ep$ acts by multiplication by $-\ep^2\mu^2-2\mu+|\xi|^2$, whose roots are $\mu=(\pm\jb{\ep\xi}-1)/\ep^2$. Accordingly, we define
\[
U_\ep(t)=e^{it(A-1)/\ep^2},\qquad V_\ep(t)=e^{-it(A+1)/\ep^2},\qquad U_0(t)=e^{-it\Delta/2}.
\]
All three groups are unitary on every $H^s$ and commute with translations. For finite $s_0\in\RR$ let
\begin{equation}\label{eq:K}
\begin{aligned}
K_{\ep,s_0}G(t)&=\int_{s_0}^t\frac{U_\ep(t-s)-V_\ep(t-s)}{2iA}G(s)\dd s,\\
K_{0,s_0}G(t)&=\frac1{2i}\int_{s_0}^tU_0(t-s)G(s)\dd s .
\end{aligned}
\end{equation}
The integrals have their oriented meaning when $t<s_0$. A direct computation shows that $b=K_{\ep,s_0}G$ solves $B_\ep b=G$ with $(b,b_t)(s_0)=(0,0)$, and that $b=K_{0,s_0}G$ solves $B_0b=G$ with $b(s_0)=0$, where $B_0=2i\partial_t-\Delta$.

\begin{lemm}[Propagator estimates]\label{lem:prop}
For $0\le\ep\le1$, $s_0\in\RR$, $G\in N^1$ and $f\in H^{3/2}$,
\begin{align}
\|K_{\ep,s_0}G\|_{\cS^1}+\|K_{\ep,s_0}G\|_{\cY}&\le C\|G\|_{N^1},\label{eq:prop1}\\
\|U_\ep(t)f\|_{\cS^1\cap\cY}+\|V_\ep(t)f\|_{\cS^1\cap\cY}&\le C\|f\|_{H^{3/2}}\quad(\ep>0),\label{eq:prop2}
\end{align}
and $\|U_0(t)f\|_{\cS^1\cap\cY}\le C\|f\|_{H^1}$. The operator $K_{\ep,s_0}$ extends to $s_0=\pm\infty$, and \eqref{eq:prop1} holds for these values as well.
\end{lemm}

\begin{proof}
\emph{The forced propagator.}
For finite $s_0$ and $\ep>0$, apply Lemma~\ref{lem:strichartz} to
$b=K_{\ep,s_0}G$ and $\nabla b$. The data vanish at $s_0$, so $A\ge1$ gives
\[
  \|b\|_{\cS^1}\lesssim\|b\|_X+\|\nabla b\|_X\lesssim\|G\|_{N^1}.
\]
Now \eqref{eq:interp} and $H^1\hookrightarrow L^6$ give the $Z$ bound.
For $\ep=0$ use the Schr\"odinger estimates in the proof of Lemma~\ref{lem:strichartz}.

\smallskip
\noindent\emph{The free propagators.}
Both $U_\ep(t)f$ and $V_\ep(t)f$ solve $B_\ep b=0$. Their initial velocities satisfy
\[
  \begin{aligned}
    \ep^2\|A^{-1/2}\partial_tU_\ep(0)f\|_2 &=\|A^{-1/2}(A-1)f\|_2\le\|A^{1/2}f\|_2,\\
    \ep^2\|A^{-1/2}\partial_tV_\ep(0)f\|_2 &=\|A^{-1/2}(A+1)f\|_2\le2\|A^{1/2}f\|_2 .
  \end{aligned}
\]
Thus each initial energy norm is at most $3\|A^{1/2}f\|_2$.
Repeating this for $\nabla f$ gives \eqref{eq:prop2} since
$\|A^{1/2}f\|_{H^1}\le\|f\|_{H^{3/2}}$. For $U_0$ we use the Schr\"odinger estimate.

\smallskip
\noindent\emph{Infinite lower limits.}
For $s_0<s_1$, the integrals outside $[s_0,s_1]$ cancel. By \eqref{eq:prop1},
\[
  \|K_{\ep,s_0}G-K_{\ep,s_1}G\|_{\cS^1\cap\cY} \le 2C\|\mathbf 1_{[s_0,s_1]}G\|_{N^1}.
\]
The Cauchy criterion gives both limits, and \eqref{eq:prop1} passes to the limit.
\end{proof}

\subsection{The limiting NLS}

\begin{lemm}[Defocusing NLS with a finite or infinite matching time]\label{lem:nls}
Let $M>0$, let $\phi\in H^1(\RR^3)$ with $\|\phi\|_{H^1}\le m\le M$, and let $\sigma\in[-\infty,\infty]$. There is a unique global solution $W\in C(\RR;H^1)$ of
\begin{equation}\label{eq:nls-duhamel}
W(t)=U_0(t)\phi-K_{0,\sigma}F(W)(t).
\end{equation}
For finite $\sigma$ this means $W(\sigma)=U_0(\sigma)\phi$. For $\sigma=\pm\infty$ it means $\|W(t)-U_0(t)\phi\|_{H^1}\to0$ as $t\to\pm\infty$. Moreover, uniformly in $\sigma$,
\begin{equation}\label{eq:nls-bound}
\|W\|_{\cS^1}+\|W\|_{\cY}\le C_Mm,\qquad \|F(W)\|_{N^1}\le C_Mm^3 .
\end{equation}
\end{lemm}

\begin{rema}
Lemma~\ref{lem:nls} is a quantitative form of the classical scattering theory for the defocusing cubic NLS on $\RR^3$ \cite{gv85nls,ls,caz,ckstt04}. What we need is that the bounds are linear in the size $m$ of the profile and independent of the matching time. Linearity in $m$ is essential, because in Section~\ref{sec:uniform} we sum these bounds over an arbitrary number of profiles. We will apply the lemma with $m=\|\phi\|_{H^2}$, which is allowed since $\|\phi\|_{H^1}\le\|\phi\|_{H^2}$.
\end{rema}

\begin{proof}[Proof of Lemma~\ref{lem:nls}]
The case $m=0$ gives $W=0$. Assume $m>0$.
By \eqref{eq:K}, the integral equation \eqref{eq:nls-duhamel} gives
\[
  2iW_t-\Delta W+3|W|^2W=0 .
\]
With the change of time $w(s)=W(-2s)$ this becomes
\begin{equation}\label{eq:nls-std}
  iw_s=-\Delta w+3|w|^2w .
\end{equation}

\smallskip
\noindent\emph{Step 1. Local theory and conservation laws.}
On a short interval $I$, Sobolev embedding gives
\[
  \|w\|_{Z(I)}\lesssim |I|^{1/5}\|w\|_{L^\infty_sH^1_x(I)} .
\]
Together with \eqref{eq:products}, \eqref{eq:diff-products} and the Schr\"odinger estimate,
this makes the Duhamel map a contraction on a ball in $\cS^1(I)$.
The length of $I$ depends only on the $H^1$ norm of the data.

The conserved mass and energy are
\[
  \|w(s)\|_2^2,\qquad
  \|\nabla w(s)\|_2^2+\tfrac32\|w(s)\|_4^4 .
\]
To justify conservation, first note that for each integer $k\ge1$,
\[
  \|\nabla^kF(w)\|_N\lesssim_k\|w\|_Z^2\|\nabla^kw\|_Q .
\]
Indeed, apply the Leibniz rule, the Gagliardo--Nirenberg inequality between
$L^5$ and $\dot W^{k,10/3}$ to each factor, and H\"older's inequality in time.
On intervals where $\|w\|_Z$ is small, the right-hand side can be absorbed in the
Strichartz estimate. Thus smooth data retain their regularity on compact subintervals
of the $H^1$ lifespan. Integration by parts gives conservation for smooth data,
and approximation and continuous dependence extend it to $H^1$ data.

For finite $\sigma$, unitarity gives
\[
  \|w(-\sigma/2)\|_{H^1}=\|U_0(\sigma)\phi\|_{H^1} =\|\phi\|_{H^1}\le m .
\]
Since $\|w\|_4^4\lesssim\|w\|_{H^1}^4$ and $m\le M$, conservation gives global existence and
\begin{equation}\label{eq:nls-H1}
  \sup_s\|w(s)\|_{H^1}\le C_Mm .
\end{equation}

\smallskip
\noindent\emph{Step 2. Matching at infinity.}
Consider $\sigma=+\infty$. The argument for $-\infty$ is symmetric.
For $0<\delta\le m$, choose $T$ so large that
\[
  \|U_0(t)\phi\|_{Q^1([T,\infty))}\le\delta .
\]
On $[T,\infty)$ we consider the Duhamel map
\[
  b\longmapsto U_0(t)\phi-K_{0,\infty}F(b)
\]
on the closed set defined by
\[
  \|b\|_{L^\infty_tH^1_x}\le2m,\qquad \|b\|_{Q^1}\le2\delta .
\]
By \eqref{eq:interp} and \eqref{eq:products}, every such $b$ satisfies
\[
  \|b\|_Z\lesssim m^{1/3}\delta^{2/3},
  \qquad
  \|F(b)\|_{N^1}\lesssim m^{2/3}\delta^{7/3}.
\]
The second estimate and Lemma~\ref{lem:prop} show that the map preserves this set
for small $\delta$. By \eqref{eq:diff-products} and
$\|b-c\|_Z\lesssim\|b-c\|_{\cS^1}$, it is a contraction in $\cS^1$.

For the fixed point, \eqref{eq:prop1} gives
\[
  \|W(t)-U_0(t)\phi\|_{H^1} \lesssim\|F(W)\|_{N^1([t,\infty))}\longrightarrow0
  \qquad(t\to\infty).
\]
Step~1 extends the solution from $T$ to the whole line with
$\sup_t\|W(t)\|_{H^1}\le C_Mm$. The group property gives \eqref{eq:nls-duhamel}
on all of $\RR$.

\smallskip
\noindent\emph{Step 3. The interaction Morawetz estimate.}
For a smooth, rapidly decaying solution of \eqref{eq:nls-std}, set
\[
  \rho=|w|^2,\qquad p_j=\IM(\bar w\,\partial_jw),\qquad
  T_{jk}=\RE(\partial_j\bar w\,\partial_kw).
\]
Summing over repeated spatial indices, we obtain
\[
  \begin{aligned}
    \partial_s\rho&=-2\partial_jp_j,\\
    \partial_sp_k&=-2\partial_jT_{jk}+\tfrac12\partial_k\Delta\rho
                     -\tfrac32\partial_k(\rho^2).
  \end{aligned}
\]
Let $\beta(x)=|x|$, with subscripts denoting spatial derivatives.
Since $|\nabla\beta|=1$ almost everywhere, the interaction Morawetz action satisfies
\[
  \begin{aligned}
    \cM(s)&=\iint\rho(s,y)\,\beta_k(x-y)\,p_k(s,x)\dd x\dd y,\\
    |\cM(s)|&\le\|w(s)\|_2^3\|\nabla w(s)\|_2 .
  \end{aligned}
\]
Differentiating and integrating by parts, we find
\[
  \begin{aligned}
    \cM'(s)={}&2\iint\beta_{jk}(x-y)
       \big[\rho(y)T_{jk}(x)-p_j(y)p_k(x)\big]\dd x\dd y\\
    &+\tfrac32\iint\Delta\beta(x-y)\rho(y)\rho(x)^2\dd x\dd y\\
    &-\tfrac12\iint\Delta^2\beta(x-y)\rho(y)\rho(x)\dd x\dd y .
  \end{aligned}
\]
To see that the first term is nonnegative, symmetrize in $x,y$ and diagonalize
the positive semidefinite Hessian of $\beta$. For each unit eigenvector $e$ we use
\[
  |e\cdot p|^2\le\rho\, e^TTe,\qquad
  2\alpha\gamma\le\alpha^2+\gamma^2 .
\]
For the remaining two terms we use the distributional identities in $\RR^3$
\[
  \Delta\beta=\frac{2}{|x|},\qquad -\Delta^2\beta=8\pi\delta_0 .
\]
Thus the second term is nonnegative and the third equals $4\pi\int\rho^2\dd x$.
Integrating in time and returning to $W$ yields
\begin{equation}\label{eq:morawetz}
  \|W\|_{L^4_{t,x}}^4=2\|w\|_{L^4_{s,x}}^4 \le C\sup_s\big(\|w(s)\|_2^3\|\nabla w(s)\|_2\big)\le C_Mm^4 .
\end{equation}
To justify the computation, convolve $\beta$ with an even nonnegative approximate identity.
This preserves convexity and the bound $|\nabla\beta|\le1$.
Integrate on a compact time interval and remove the regularization.
Approximation on compact intervals then gives the estimate for $H^1$ data.

\smallskip
\noindent\emph{Step 4. Global spacetime bounds.}
We first convert the $L^4$ estimate into smallness in $Z$ on suitable intervals.
By interpolation and the embeddings $H^1\hookrightarrow L^6$ and
$W^{1,10/3}\hookrightarrow L^{15}$, we have on any interval $I$
\[
  \begin{aligned}
    \|W\|_{L^8_{t,x}} &\le \|W\|_{L^\infty_tL^6_x}^{7/12}\|W\|_{L^{10/3}_tL^{15}_x}^{5/12} \lesssim\|W\|_{\cS^1},\\
    \|W\|_Z &\le\|W\|_{L^4_{t,x}}^{3/5}\|W\|_{L^8_{t,x}}^{2/5} \lesssim\|W\|_{L^4_{t,x}}^{3/5}\|W\|_{\cS^1}^{2/5}.
  \end{aligned}
\]
Suppose $\|W\|_{L^4(I)}\le b_M$ and put $H_I=\|W\|_{\cS^1(I)}$.
The Duhamel formula from a finite endpoint of $I$, \eqref{eq:nls-H1} and
\eqref{eq:products} give
\[
  H_I\le C_Mm+CH_I\|W\|_{Z(I)}^2 \le C_Mm+Cb_M^{6/5}H_I^{9/5}.
\]
Choose $b_M>0$ so that $Cb_M^{6/5}(2C_MM)^{4/5}\le1/4$.
Continuity on finite subintervals then gives $H_I\le2C_Mm$.

By \eqref{eq:morawetz}, we can cover the two half-lines by at most
$2+C_Mm^4b_M^{-4}\le C_M$ such intervals. Summing gives $\|W\|_{\cS^1}\le C_Mm$.
Then \eqref{eq:interp} and \eqref{eq:products} yield \eqref{eq:nls-bound} uniformly in $\sigma$.
\end{proof}

\subsection{Convergence of the propagators}

\begin{lemm}[Convergence for fixed data and forcing]\label{lem:conv}
Let $\ep_n\to0$ and write $U_n=U_{\ep_n}$. Then:
\begin{enumerate}[label={\rm(\roman*)}]
\item for every $\phi\in H^2$,
\begin{equation}\label{eq:conv-free}
\|U_n(t)\phi-U_0(t)\phi\|_{\cY}\longrightarrow0;
\end{equation}
\item for every $G\in N^1$ and every sequence of real numbers $s_n\to\sigma\in[-\infty,\infty]$,
\begin{equation}\label{eq:conv-forced}
\|K_{\ep_n,s_n}G-K_{0,\sigma}G\|_{\cY}\longrightarrow0;
\end{equation}
\item let $T_yf(x)=f(x-y)$. If $|\tau_n|+|y_n|\to\infty$, then $T_{y_n}U_n(\tau_n)\phi\rightharpoonup0$ weakly in $H^2$ for every $\phi\in H^2$. If $(\tau_n,y_n)\to(\tau,y)\in\RR^{1+3}$, then $T_{y_n}U_n(\tau_n)\to T_yU_0(\tau)$ strongly on $H^2$, and the same holds for the adjoints.
\end{enumerate}
\end{lemm}

\begin{proof}
The symbol of $U_\ep(t)$ is $e^{it\omega_\ep(\xi)}$, where
\[
  \omega_\ep(\xi)=\frac{|\xi|^2}{(1+\ep^2|\xi|^2)^{1/2}+1}
  \longrightarrow\frac{|\xi|^2}{2}.
\]
Dominated convergence gives $U_n(t)\phi\to U_0(t)\phi$ in $H^2$ uniformly on
compact time intervals. To pass to global spacetime norms, we first establish
a decay estimate uniform in $\ep$.

\smallskip
\noindent\emph{Uniform dispersion.}
For $\widehat\phi\in C_c^\infty$ we claim that
\begin{equation}\label{eq:uniform-disp}
  \|U_\ep(t)\phi\|_\infty\le C_\phi(1+|t|)^{-3/2}
  \qquad(0\le\ep\le1).
\end{equation}
For $|t|\le1$ this follows by Fourier inversion. For $|t|\ge1$ consider the phase
$\omega_\ep(\xi)+x\cdot\xi/t$. Its Hessian has eigenvalues
\[
  (1+\ep^2|\xi|^2)^{-1/2}\quad\text{(twice)},\qquad
  (1+\ep^2|\xi|^2)^{-3/2}.
\]
On a fixed ball containing the support of $\widehat\phi$, these have a uniform
positive lower bound, and all derivatives of $\omega_\ep$ are uniformly bounded.

By strict convexity, the region where the gradient of the phase has size at most
$|t|^{-1/2}$ has volume $O_\phi(|t|^{-3/2})$.
On each dyadic region where the gradient has size $r\in[|t|^{-1/2},1]$,
the volume is $O_\phi(r^3)$ and each derivative of the cutoff costs $O_\phi(r^{-1})$.
Integrating by parts twice along the gradient and summing over these regions gives
\[
  \sum_{\substack{r\in 2^{\ZZ}\\ |t|^{-1/2}\le r\le1}}
      r^3(|t|r^2)^{-2} \lesssim |t|^{-3/2}.
\]
Where the gradient exceeds one, two integrations by parts give $O_\phi(|t|^{-2})$.
This completes the proof of the uniform decay estimate \eqref{eq:uniform-disp}.

\smallskip
\noindent\emph{(i) Free evolution.}
For $\widehat\phi\in C_c^\infty$, interpolation of \eqref{eq:uniform-disp}
with $L^2$ conservation gives
\[
  \|U_\ep(t)\phi\|_p^p\le C_\phi(1+|t|)^{-3(p-2)/2},
  \qquad p\in\{10/3,5\}.
\]
Both majorants are integrable in time. Dominated convergence now gives
\eqref{eq:conv-free}, first for these data and then, by density and
\eqref{eq:prop2}, for every $\phi\in H^2$.

\smallskip
\noindent\emph{(ii) Forced evolution.}
First take $G$ smooth and compactly supported in spacetime.
We treat the two terms of \eqref{eq:K} separately.

For the $U_\ep$ term, split the oriented integral at the moving endpoint using
\[
  \int_{s_n}^t f(s)\dd s =\int_{-\infty}^t\mathbf 1_{s\ge s_n}f(s)\dd s
   -\int_t^\infty\mathbf 1_{s\le s_n}f(s)\dd s .
\]
For each fixed $s$, part~(i), \eqref{eq:prop2} and the strong convergence
of $A_{\ep_n}^{-1}$ to the identity on $H^2$ give
\[
  U_n(t-s)A_{\ep_n}^{-1}G(s)\longrightarrow U_0(t-s)G(s)
  \quad\text{in }\cY.
\]
Restriction to $t\ge s$ or $t\le s$ only decreases the norms.
Minkowski's inequality and dominated convergence in $s$ apply with majorant
$C\|G(s)\|_{H^2}$. This handles finite and infinite limits of $s_n$.

For the $V_\ep$ term, put $\ep=\ep_n$ and use
\[
  \partial_sV_\ep(t-s)=i(A+1)\ep^{-2}V_\ep(t-s).
\]
Integrating by parts gives
\[
  \begin{aligned}
    \int_{s_n}^t A^{-1}V_\ep(t-s)G(s)\dd s &=\frac{\ep^2}{iA(A+1)}
        \Big[G(t)-V_\ep(t-s_n)G(s_n)\\
    &\hspace{3.5em}{}-\int_{s_n}^tV_\ep(t-s)\partial_sG(s)\dd s\Big].
  \end{aligned}
\]
The multiplier $[A(A+1)]^{-1}$ is bounded on $H^2$ and commutes with $V_\ep$.
By Sobolev embedding, \eqref{eq:prop2} and Minkowski's inequality, the
$\cY$ norm of the left-hand side is bounded by
\[
  C\ep^2\Big(
     \|G\|_{L^{10/3}_tH^2_x}+\|G\|_{L^5_tH^2_x}
     +\sup_s\|G(s)\|_{H^2}+\|\partial_sG\|_{L^1_tH^2_x}
  \Big).
\]
This tends to zero uniformly in $s_n$. Density and \eqref{eq:prop1} extend
\eqref{eq:conv-forced} to $G\in N^1$.

\smallskip
\noindent\emph{(iii) Translated free solutions.}
If $|\tau_n|\to\infty$, take $\widehat\phi,\widehat g\in C_c^\infty$.
By \eqref{eq:uniform-disp},
\[
  |\jb{T_{y_n}U_n(\tau_n)\phi,g}_{H^2}| \le\|U_n(\tau_n)\phi\|_\infty\|\jb{\nabla}^4g\|_1 \le C_{\phi,g}(1+|\tau_n|)^{-3/2}.
\]
The bound is uniform in $y_n$, so density gives weak convergence to zero.

If $\tau_n$ stays bounded while $|y_n|\to\infty$, pass to a subsequence with
$\tau_n\to\tau$. Then $U_n(\tau_n)\phi\to U_0(\tau)\phi$ strongly in $H^2$,
and translations of the limit converge weakly to zero.
For any diverging sequence of frames, every subsequence has a further
subsequence covered by one of these two cases. This gives weak convergence
along the full sequence.

For finite limits, strong convergence follows directly from the symbols.
For the adjoints we replace $(\tau_n,y_n)$ by $(-\tau_n,-y_n)$.
\end{proof}

\begin{rema}
Lemma~\ref{lem:conv} gives convergence for fixed data in spacetime norms. We never need an operator-norm comparison between $U_\ep(t)$ and $U_0(t)$ that is uniform in time. Such a comparison is false, since the phases $t\omega_\ep$ and $t|\xi|^2/2$ separate at large times.
\end{rema}

\section{Uniform spacetime control of the zero-velocity profile}\label{sec:uniform}

\subsection{Profile decomposition}

\begin{lemm}[Finite extraction]\label{lem:extract}
Let $\ep_n\to0$, let $\|a_n\|_{H^2}\le M$, and let $0<\delta\le1$. After passing to a subsequence, there exist an integer $J\le CM^6\delta^{-6}$ (possibly $J=0$), functions $\phi^1,\dots,\phi^J\in H^2$, times $t_n^j\in\RR$, points $x_n^j\in\RR^3$ and remainders $r_n\in H^2$ such that
\begin{equation}\label{eq:decomp}
\begin{aligned}
&a_n=\sum_{j=1}^JT_{x_n^j}U_n(-t_n^j)\phi^j+r_n,\\
&|t_n^j-t_n^k|+|x_n^j-x_n^k|\longrightarrow\infty\quad(j\neq k),\\
&\|a_n\|_{H^2}^2=\sum_{j=1}^J\|\phi^j\|_{H^2}^2+\|r_n\|_{H^2}^2+o(1),\\
&\limsup_{n\to\infty}\|U_n(t)r_n\|_Z\le\delta .
\end{aligned}
\end{equation}
Moreover, each sequence $(-t_n^j)_n$ converges in $[-\infty,\infty]$.
\end{lemm}

\begin{proof}
\emph{Step 1. Extraction of a nonzero profile.}
Start with $r_n^0=a_n$. At the $k$-th stage assume that
\[
  \limsup_n\|r_n^k\|_{H^2}\le M,\qquad
  T_{-x_n^j}U_n(t_n^j)r_n^k\rightharpoonup0
  \quad\text{in }H^2\quad (1\le j\le k).
\]
If $\limsup_n\|U_nr_n^k\|_Z\le\delta$, we stop.
Otherwise we pass to a subsequence on which $\|U_nr_n^k\|_Z>\delta$.
Using \eqref{eq:prop2} for the $Q$ norm, we find for large $n$ that
\[
  \delta^5<\|U_nr_n^k\|_5^5 \le\|U_nr_n^k\|_\infty^{5/3}\|U_nr_n^k\|_{10/3}^{10/3} \le (CM)^{10/3}\|U_nr_n^k\|_\infty^{5/3}.
\]
Thus we can choose $(t_n,x_n)$ and pass to a further subsequence so that
\[
  |(U_n(t_n)r_n^k)(x_n)|\ge c\delta^3M^{-2},
  \qquad T_{-x_n}U_n(t_n)r_n^k\rightharpoonup\phi
  \quad\text{in }H^2.
\]
Point evaluation is continuous on $H^2(\RR^3)$. Consequently,
\[
  |\phi(0)|\ge c\delta^3M^{-2},
  \qquad \|\phi\|_{H^2}\ge c'\delta^3M^{-2}.
\]

\smallskip
\noindent\emph{Step 2. Subtraction and orthogonality.}
Subtract the profile in its original frame by setting
\[
  r_n^{k+1}=r_n^k-T_{x_n}U_n(-t_n)\phi .
\]
In the new frame, the definition of $\phi$ gives
\[
  T_{-x_n}U_n(t_n)r_n^{k+1} =T_{-x_n}U_n(t_n)r_n^k-\phi\rightharpoonup0
  \quad\text{in }H^2 .
\]
In particular, the inner product of this remainder with $\phi$ tends to zero.
Expanding the squared norm and using unitarity, we obtain
\[
  \|r_n^k\|_{H^2}^2 =\|\phi\|_{H^2}^2+\|r_n^{k+1}\|_{H^2}^2+o(1).
\]

\smallskip
\noindent\emph{Step 3. Separation of frames.}
If the new frame failed to diverge from an old frame, we could pass to a
subsequence with $(t_n-t_n^j,x_n-x_n^j)\to(\tau,y)$. Write
\[
  T_{-x_n}U_n(t_n)r_n^k =\big[T_{-(x_n-x_n^j)}U_n(t_n-t_n^j)\big]\,
    T_{-x_n^j}U_n(t_n^j)r_n^k .
\]
By Lemma~\ref{lem:conv}(iii), the bracketed operators and their adjoints
converge strongly. The last factor tends weakly to zero by induction.
This forces $\phi=0$, contradicting Step~1.

With the frames now separated, Lemma~\ref{lem:conv}(iii) gives
\[
  T_{-x_n^j}U_n(t_n^j)T_{x_n}U_n(-t_n)\phi =T_{x_n-x_n^j}U_n(t_n^j-t_n)\phi\rightharpoonup0 .
\]
Thus subtraction preserves weak convergence to zero in every old frame.
We complete the induction step by setting
\[
  (t_n^{k+1},x_n^{k+1})=(t_n,x_n),\qquad \phi^{k+1}=\phi .
\]

\smallskip
\noindent\emph{Step 4. Termination.}
Summing the squared norm identities and using the lower bound from Step~1 gives,
after any $J$ extractions,
\[
  cJ\delta^6M^{-4}\le\sum_{j=1}^J\|\phi^j\|_{H^2}^2\le M^2 .
\]
Hence the procedure stops after at most $CM^6\delta^{-6}$ steps.
Taking $r_n=r_n^J$ gives \eqref{eq:decomp}, and a final subsequence makes
each $-t_n^j$ converge in $[-\infty,\infty]$.
\end{proof}

\subsection{From a small defect to the exact profile}

\begin{lemm}[Lifting a small forcing defect]\label{lem:lift}
Let $0<\ep\le1$ and let $h$ solve \eqref{eq:h} with $\|a\|_{H^2}\le M$. Let $G\in N^1$, and let $b$ solve $B_\ep b=-G$ with $(b,b_t)(0)=(a,0)$ and
\begin{equation}\label{eq:lift-hyp}
\|b\|_{\cS^1}+\|b\|_Z\le B .
\end{equation}
There is $\kappa=\kappa(M,B)>0$, independent of $\ep$, such that if $\|F(b)-G\|_N\le\kappa$, then
\begin{equation}\label{eq:lift}
\|h\|_Z\le B+2\qquad\text{and}\qquad\|h\|_X+\|\nabla h\|_X\le C_{M,B}.
\end{equation}
\end{lemm}

\begin{proof}
Put $w=h-b$ and $e=F(b)-G$. Then
\[
  B_\ep w=-[F(h)-F(b)]-e,\qquad (w,w_t)(0)=(0,0).
\]
All the norms used below are finite on bounded intervals. Indeed,
$h\in C(\RR;H^2)$ by Lemma~\ref{lem:cauchy}, so $h,\nabla h\in Q(I)$ and
$h\in Z(I)$ for bounded $I$. For $b$, approximation of $G$ by smooth functions
gives the bounds and trace continuity in \eqref{eq:strichartz}.

\smallskip
\noindent\emph{Step 1. Subdivision under the bootstrap assumption.}
Take a bounded interval $I_0$ with one endpoint at zero. Assume that
\[
  \|w\|_{Z(I_0)}\le1,\qquad\text{so that}\qquad
  \|h\|_{Z(I_0)}\le B+1 .
\]
For a small absolute constant $\eta>0$, partition $I_0$ into consecutive intervals
$I$ by dividing the integral of $|h|^5+|b|^5$ into portions of size $(\eta/2)^5$,
with a possibly smaller last portion. Then
\[
  \|h\|_{Z(I)}+\|b\|_{Z(I)}\le\eta
\]
on each interval, and the number of intervals is bounded by
\begin{equation}\label{eq:count}
  1+(2/\eta)^5\big((B+1)^5+B^5\big).
\end{equation}

\smallskip
\noindent\emph{Step 2. Estimates on each interval.}
Let $s$ be the endpoint of $I$ closer to zero.
Applying \eqref{eq:strichartz} and \eqref{eq:products} to $h$ and its spatial derivatives gives
\[
  \begin{aligned}
    \|h\|_{X(I)}+\|\nabla h\|_{X(I)} &\le C\big(D_\ep(h;s)+D_\ep(\nabla h;s)\big)\\
    &\quad+C\eta^2\big(\|h\|_{X(I)}+\|\nabla h\|_{X(I)}\big).
  \end{aligned}
\]
For the difference we use the equation for $w$ to obtain
\[
  \|w\|_{X(I)} \le CD_\ep(w;s)+C\|e\|_{N(I)}+C\eta^2\|w\|_{X(I)} .
\]
Choose $\eta$ so that $C\eta^2\le1/2$ and absorb the last term in each estimate.
At the initial endpoint,
\[
  D_\ep(h;0)+D_\ep(\nabla h;0)\lesssim\|a\|_{H^{3/2}}\le M,
  \qquad D_\ep(w;0)=0 .
\]
Each exit trace supplies the data for the next interval.
Iterating with the bound \eqref{eq:count} gives
\[
  \|h\|_{X(I_0)}+\|\nabla h\|_{X(I_0)}\le C_{M,B},
  \qquad \|w\|_{Q(I_0)}\le C_B\|e\|_N .
\]

\smallskip
\noindent\emph{Step 3. Closing the bootstrap.}
The bound for $\nabla h$ in $X$ controls its $L^\infty_tL^2_x$ norm.
By Sobolev embedding and \eqref{eq:lift-hyp},
\[
  \|\nabla w\|_{Q(I_0)}+\|w\|_{L^\infty_tL^6_x(I_0)}\le C_{M,B}.
\]
For $\kappa=\kappa(M,B)$ small enough, \eqref{eq:interp} and the $Q$ bound from Step~2 give
\[
  \|w\|_{Z(I_0)}\le C_{M,B}\|e\|_N^{1/2} \le C_{M,B}\kappa^{1/2}\le\tfrac12 .
\]
The improved bound is uniform in the length of $I_0$, so continuity gives
$\|w\|_{Z(\RR_\pm)}\le1/2$ on each half-line. Thus $\|h\|_Z\le B+2$.
Applying Step~2 on both half-lines gives the global $X$ bounds for $h$ and $\nabla h$ in \eqref{eq:lift}.
\end{proof}

\subsection{The uniform bound}

\begin{prop}\label{prop:uniform}
For every $M>0$ there exist $K_M<\infty$ and $\ep_*(M)\in(0,1]$ such that every solution $h$ of \eqref{eq:h} with $\|a\|_{H^2}\le M$ and $0<\ep\le\ep_*(M)$ satisfies
\begin{equation}\label{eq:uniform}
\|h\|_Z+\|h\|_X+\|\nabla h\|_X\le K_M .
\end{equation}
\end{prop}

\begin{proof}
It suffices to bound $\|h\|_Z$. Indeed, once $\|h\|_Z$ is bounded, we apply the first estimate in the proof of Lemma~\ref{lem:lift} to $h$ alone, on at most $1+\eta^{-5}\|h\|_Z^5$ intervals on each half-line, and obtain the bound for $\|h\|_X+\|\nabla h\|_X$.

Suppose that the bound for $\|h\|_Z$ fails. Then there are $\ep_n\downarrow0$ and data $\|a_n\|_{H^2}\le M$ such that the solutions $h_n$ of \eqref{eq:h} satisfy $\|h_n\|_Z>n$, where the norm may be infinite. We apply Lemma~\ref{lem:extract} with a tolerance $\delta\in(0,1]$, to be fixed below depending only on $M$. We stress that the required smallness of $\delta$ will not depend on the number $J$ of profiles.

\emph{Step 1: nonlinear profiles.} For each $j$, let $W^j$ be the solution of \eqref{eq:nls-duhamel} given by Lemma~\ref{lem:nls} with $\phi=\phi^j$ and $\sigma_j=\lim_n(-t_n^j)\in[-\infty,\infty]$. Put
\[
\cT_n^jW(t,x)=W(t-t_n^j,x-x_n^j),\qquad P_n=\sum_{j=1}^J\cT_n^jW^j,\qquad G_n=\sum_{j=1}^J\cT_n^jF(W^j).
\]
Let $m_j=\|\phi^j\|_{H^2}$. By \eqref{eq:decomp}, $\sum_jm_j^2\le M^2$, and hence $\sum_jm_j^p\le M^p$ for every $p\ge2$. By Lemma~\ref{lem:nls},
\begin{equation}\label{eq:Gn}
\|G_n\|_{N^1}\le C_M\sum_{j=1}^Jm_j^3\le C_MM^3 .
\end{equation}
We claim that
\begin{equation}\label{eq:Pn}
\limsup_{n\to\infty}\big(\|P_n\|_Q+\|P_n\|_Z\big)\le C_M,\qquad \|F(P_n)-G_n\|_N\longrightarrow0 .
\end{equation}
To see this, approximate each $W^j$ in $\cY$ by a function with compact support in spacetime. By \eqref{eq:decomp}, the translated supports become pairwise disjoint for large $n$. Thus for $p\in\{10/3,5\}$, the $p$-th power of the $L^p$ norm of $P_n$ tends to $\sum_j\|W^j\|_p^p$, which is at most $C_M\sum_jm_j^p\le C_MM^p$. On disjoint supports the identity $F(\sum_j\cT_n^jW^j)=\sum_j\cT_n^jF(W^j)$ holds exactly, and \eqref{eq:products} controls the approximation errors. The rate of convergence may depend on the profiles, but the bounds do not.

\emph{Step 2: an approximate solution with exact data.} Let $A_n=A_{\ep_n}$, $V_n=V_{\ep_n}$, and
\begin{equation}\label{eq:bn}
b_n(t)=H_n(t)a_n-K_{\ep_n,0}G_n(t),\qquad H_n(t)=U_n(t)\frac{1+A_n^{-1}}{2}+V_n(t)\frac{1-A_n^{-1}}{2}.
\end{equation}
The coefficients are chosen so that $H_n(0)=1$ and $\partial_tH_n(0)=0$. Indeed,
\[
\ep_n^2\partial_tH_n(0)=\tfrac{i}{2}\big[(A_n-1)(1+A_n^{-1})-(A_n+1)(1-A_n^{-1})\big]=0 .
\]
Since $K_{\ep_n,0}G_n$ has zero data at $t=0$, the function $b_n$ solves $B_{\ep_n}b_n=-G_n$ with $(b_n,\partial_tb_n)(0)=(a_n,0)$, which are the data of $h_n$. By Lemma~\ref{lem:prop} and \eqref{eq:Gn},
\begin{equation}\label{eq:bn-bound}
\|b_n\|_{\cS^1}+\|b_n\|_Z\le B_M,
\end{equation}
where $B_M$ depends only on $M$, and not on $J$, $\delta$ or $n$. Moreover, by \eqref{eq:prop2},
\begin{equation}\label{eq:Hn-Un}
\|(H_n-U_n)a_n\|_{\cY}\lesssim\|(1-A_n^{-1})a_n\|_{H^{3/2}}\lesssim\ep_n^{1/2}M,
\end{equation}
since $1-(1+s^2)^{-1/2}\le\min(1,s^2)\le s^{1/2}$ for $s\ge0$.

\emph{Step 3: comparison with the nonlinear profiles.} By \eqref{eq:decomp} and the translation invariance of $K_{\ep,s_0}$,
\[
U_n(t)a_n-K_{\ep_n,0}G_n(t)-U_n(t)r_n=\sum_{j=1}^JT_{x_n^j}\Big[U_n(\cdot)\phi^j-K_{\ep_n,-t_n^j}F(W^j)\Big](t-t_n^j).
\]
By \eqref{eq:conv-free}, \eqref{eq:conv-forced} and \eqref{eq:nls-duhamel}, each bracket converges to $W^j$ in $\cY$. Since $J$ is fixed, summing over $j$ and using \eqref{eq:Hn-Un}, we obtain
\begin{equation}\label{eq:bn-Pn}
\|b_n-P_n-U_n(t)r_n\|_{\cY}\longrightarrow0 .
\end{equation}
In particular, $\limsup_n\|b_n-P_n\|_Z\le\delta$ by \eqref{eq:decomp}. Note that we do not need the free remainder to be small in $Q$.

\emph{Step 4: the defect.} By the last inequality of \eqref{eq:products}, \eqref{eq:Pn} and \eqref{eq:bn-bound},
\begin{equation}\label{eq:defect}
\limsup_{n\to\infty}\|F(b_n)-G_n\|_N\le\limsup_{n\to\infty}\Big(\|F(b_n)-F(P_n)\|_N+\|F(P_n)-G_n\|_N\Big)\le C_M\delta .
\end{equation}
The constant $C_M$ here comes only from \eqref{eq:nls-bound}, the bound $\sum_jm_j^2\le M^2$, \eqref{eq:Gn} and \eqref{eq:bn-bound}. We may therefore fix $\delta=\delta(M)>0$ in advance with $C_M\delta<\kappa(M,B_M)/2$, where $\kappa$ is given by Lemma~\ref{lem:lift}. For all large $n$ in the subsequence, Lemma~\ref{lem:lift} applies to $h_n$ and $b_n$ and gives $\|h_n\|_Z\le B_M+2$. This contradicts $\|h_n\|_Z>n$.
\end{proof}

\begin{rema}[On the order of quantifiers]\label{rem:quant}
The approximation \eqref{eq:bn-Pn} holds in integrable spacetime norms after each profile has been translated to its own frame. A bounded family of data can refocus at times tending to infinity, so convergence to NLS at fixed times would not be sufficient. In the proof, the limit $n\to\infty$ is taken only for a fixed finite collection of profiles. All uniform constants, namely $B_M$, $\kappa(M,B_M)$ and the constant in \eqref{eq:defect}, are determined before the tolerance $\delta$ is chosen. This is possible because the bounds of Lemma~\ref{lem:nls} are linear in $m$, so that the aggregate quantities are controlled by $\sum_jm_j^2\le M^2$, independently of $J$. The argument gives no explicit value of the threshold $\ep_*(M)$.
\end{rema}

\section{Time regularity and the cubic corrector}\label{sec:corrector}

\begin{lemm}[Uniform regularity of the zero-velocity profile]\label{lem:reg}
Let $h$ be as in Proposition~\ref{prop:uniform} and $0<\ep\le\ep_*(M)$. Then
\begin{equation}\label{eq:reg}
\|h_t\|_X+\|h\|_{L^\infty_tH^{3/2}_x}\le C_M,\qquad \|h\|_{L^p_{t,x}}\le C_{M,p}\quad(10/3\le p<\infty).
\end{equation}
\end{lemm}

\begin{proof}
\emph{Step 1. Control of the time derivative.}
Set $q=h_t$. The regularity from Lemma~\ref{lem:cauchy} allows us to
differentiate \eqref{eq:h} in the sense of distributions. Using $h_t(0)=0$, we get
\begin{equation}\label{eq:q}
  \begin{aligned}
    B_\ep q&=-3\big(2|h|^2q+h^2\bar q\big),\\
    q(0)&=0,\qquad \ep^2q_t(0)=\Delta a-3|a|^2a .
  \end{aligned}
\end{equation}
Since $H^1\hookrightarrow L^6$ and $A^{-1/2}$ is a contraction on $L^2$,
\[
  D_\ep(q;0)\le\|\Delta a\|_2+3\|a\|_6^3\le C_M .
\]
On any interval $I$ with endpoint $s$, H\"older's inequality and
\eqref{eq:strichartz} yield
\[
  \begin{aligned}
    \|B_\ep q\|_{N(I)}&\le9\|h\|_{Z(I)}^2\|q\|_{Q(I)},\\
    \|q\|_{X(I)}&\le CD_\ep(q;s)+9C\|h\|_{Z(I)}^2\|q\|_{X(I)} .
  \end{aligned}
\]
Choose $\eta$ with $9C\eta^2\le1/2$. By \eqref{eq:uniform}, each half-line
splits into at most $1+K_M^5\eta^{-5}$ intervals with $\|h\|_{Z(I)}\le\eta$.
Absorption on each interval and iteration from zero give $\|q\|_X\le C_M$.

\smallskip
\noindent\emph{Step 2. Spatial regularity.}
Solving \eqref{eq:h} for $\Delta h$ and using the bound for $q$ gives
\[
  \|A^{-1/2}\Delta h\|_{L^\infty_tL^2_x} \le\ep^2\|A^{-1/2}q_t\|_{L^\infty_tL^2_x}
     +2\|q\|_{L^\infty_tL^2_x}+3\|h\|_{L^\infty_tL^6_x}^3 \le C_M .
\]
At high frequencies the symbol satisfies
\[
  |\xi|^2(1+\ep^2|\xi|^2)^{-1/4}\ge2^{-1/4}|\xi|^{3/2}
  \qquad (|\xi|\ge1).
\]
Together with the low-frequency bound in \eqref{eq:uniform}, this yields
$\|h\|_{L^\infty_tH^{3/2}_x}\le C_M$.

\smallskip
\noindent\emph{Step 3. Finite spacetime exponents.}
For $10/3\le p<\infty$, the three-dimensional Sobolev embeddings give
\[
  \begin{aligned}
    \|h\|_{L^\infty_tL^p_x} &\lesssim_p\|h\|_{L^\infty_tH^{3/2}_x}\le C_M,\\
    \|h\|_{L^{10/3}_tL^p_x} &\lesssim_p\|h\|_{L^{10/3}_tW^{1,10/3}_x}\le C_M .
  \end{aligned}
\]
The second line follows from \eqref{eq:uniform} and gives the endpoint $p=10/3$.
For $p>10/3$, interpolation in time yields
\[
  \|h\|_{L^p_{t,x}}\le
  \|h\|_{L^\infty_tL^p_x}^{1-10/(3p)}
  \|h\|_{L^{10/3}_tL^p_x}^{10/(3p)} \le C_{M,p}.
\]
The restriction to finite $p$ in the first embedding is essential.
\end{proof}

\begin{proof}[{\bf Proof of Theorem \ref{thm:profile}.}]
The norm $X$ controls $\sup_t\|A^{1/2}\cdot\|_2\ge\sup_t\|\cdot\|_2$ and the $Q$ norm. Hence \eqref{eq:profile-bound} and the $L^p$ bounds follow from Proposition~\ref{prop:uniform} and Lemma~\ref{lem:reg}.
\end{proof}

We now correct the real wave by the third harmonic. As in \cite{swz}, the coefficient of the corrector is determined by the non-resonant term $e^{3i\theta}v^3$. Here we use it with the full Schr\"odinger--wave profile.

\begin{lemm}[A corrected real wave with quadratic defect]\label{lem:corrector}
Let $h$ be as in Lemma~\ref{lem:reg}, and put $z=e^{i\theta}h$,
\begin{equation}\label{eq:corrector}
P=z+\bar z,\qquad c=\frac{\ep^2}{8}\big(z^3+\bar z^3\big)=\frac{\ep^2}{4}\RE\big(e^{3i\theta}h^3\big),\qquad b=P+c .
\end{equation}
Then
\begin{equation}\label{eq:corrector-est}
\begin{aligned}
\|c\|_{L^\infty L^2}+\|c\|_Q+\|c\|_Z+D_\ep(c;0)&\le C_M\ep^2,\\
\|b\|_Z\le C_M,\qquad \|L_\ep b+b^3\|_N&\le C_M\ep^2 .
\end{aligned}
\end{equation}
\end{lemm}

\begin{proof}
\emph{Step 1. Size of the corrector.}
Using $|z|=|h|$, we bound the three norms of $c$ in terms of the norms
of $h$ controlled by \eqref{eq:uniform} and \eqref{eq:reg}. In detail,
\[
  \begin{aligned}
    \|c\|_{L^\infty_tL^2_x}&\lesssim\ep^2\|h\|_{L^\infty_tL^6_x}^3,\\
    \|c\|_Q&\lesssim\ep^2\|h\|_{L^{10}_{t,x}}^3,\\
    \|c\|_Z&\lesssim\ep^2\|h\|_{L^{15}_{t,x}}^3 .
  \end{aligned}
\]
In particular, $\|b\|_Z\le2\|h\|_Z+\|c\|_Z\le C_M$.
Writing $q=h_t$, we have $z_t=e^{i\theta}(i\ep^{-2}h+q)$ and $q(0)=0$. Thus
\[
  c(0)=\tfrac{\ep^2}{8}\big(a^3+\bar a^3\big),\qquad
  c_t(0)=\tfrac{3i}{8}\big(a^3-\bar a^3\big).
\]
The algebra property of $H^2$ and $\|A^{1/2}f\|_2\le\|f\|_{H^{1/2}}$
give $D_\ep(c;0)\le C_M\ep^2$.

\smallskip
\noindent\emph{Step 2. Cancellation of the third harmonic.}
Since $L_\ep z=-3|z|^2z$, the mixed terms in $P^3$ cancel with $L_\ep P$, leaving
\begin{equation}\label{eq:P-defect}
  L_\ep P+P^3=z^3+\bar z^3 .
\end{equation}
To compute the contribution of $c$, write
$\nabla z\cdot\nabla z=\sum_k(\partial_kz)^2$ without complex conjugation.
The product rule gives
\[
  L_\ep(z^3)=3z^2L_\ep z-2\ep^{-2}z^3
    +6z\big(\ep^2z_t^2-\nabla z\cdot\nabla z\big).
\]
Substituting the equation for $L_\ep z$ eliminates the second time derivative of $h$.
The remaining time derivative contributes
\[
  \ep^2z_t^2=e^{2i\theta}\big(-\ep^{-2}h^2+2ihq+\ep^2q^2\big).
\]
Collecting terms, we obtain
\begin{equation}\label{eq:z3}
  \begin{aligned}
    L_\ep(z^3)&=-8\ep^{-2}z^3+e^{3i\theta}R,\\
    R&=12ih^2q+6\ep^2hq^2-6h\,\nabla h\cdot\nabla h-9|h|^2h^3 .
  \end{aligned}
\end{equation}
The coefficient $\ep^2/8$ in \eqref{eq:corrector} now cancels both terms
in \eqref{eq:P-defect}. Hence
\begin{equation}\label{eq:b-defect}
  L_\ep b+b^3=\frac{\ep^2}{8}\big(e^{3i\theta}R+e^{-3i\theta}\bar R\big)
            +(P+c)^3-P^3 .
\end{equation}

\smallskip
\noindent\emph{Step 3. Estimating the remaining terms.}
For the first term of \eqref{eq:b-defect}, H\"older's inequality,
\eqref{eq:uniform} and \eqref{eq:reg} give
\[
  \begin{aligned}
    \|R\|_N\lesssim{}&
      \|h\|_5^2\|q\|_Q+\ep^2\|h\|_{10}\|q\|_Q^2\\
      &+\|h\|_{10}\|\nabla h\|_Q^2+\|h\|_{50/7}^5\le C_M .
  \end{aligned}
\]
For the cubic difference, \eqref{eq:products} and Step~1 give
\[
  \|(P+c)^3-P^3\|_N \lesssim\big(\|P\|_Z+\|c\|_Z\big)^2\|c\|_Q\le C_M\ep^2 .
\]
These bounds prove \eqref{eq:corrector-est}.

The identities hold first for smooth data. To pass to general data we use
persistence of regularity and continuous dependence at fixed $\ep$ on bounded
time intervals. There $q,\nabla h\in C(H^1)$ and $h\in C(H^2)$ is bounded in space.
\end{proof}

\section{\texorpdfstring{Stability at quadratic size and proof of Theorem~\ref{thm:main}}{Stability at quadratic size and proof of Theorem 1.1}}\label{sec:stability}

\begin{lemm}[Stability with an energy-class velocity]\label{lem:stab}
Let $\cC(b)$ denote either $b^3$, for real functions, or $3|b|^2b$, for complex functions. Let $y$ and $b$ belong to $C(\RR;H^1)\cap C^1(\RR;L^2)$ and satisfy
\[
L_\ep y+\cC(y)=0,\qquad L_\ep b+\cC(b)=E,
\]
with
\begin{equation}\label{eq:stab-hyp}
\|b\|_Z\le B,\qquad D_\ep(y-b;0)+\|E\|_N\le\Gamma\ep^2 .
\end{equation}
There is $\ep_0=\ep_0(B,\Gamma)>0$ such that for $0<\ep\le\ep_0$,
\begin{equation}\label{eq:stab}
\|y-b\|_X\le C_{B,\Gamma}\ep^2 .
\end{equation}
\end{lemm}

\begin{proof}
\emph{Step 1. Separating the two contributions of the nonlinearity.}
Write $d=y-b$. Subtracting the equations gives
\[
  L_\ep d=-[\cC(b+d)-\cC(b)]-E .
\]
For either choice of $\cC$ we have the pointwise estimate
\[
  |\cC(b+d)-\cC(b)|\lesssim
  \begin{cases}
    |b|^2|d|,& |d|\le|b|,\\
    |d|^3,& |d|>|b|.
  \end{cases}
\]
We estimate the first part in $N$ and the second in $L^{4/3}_{t,x}$.
On an interval $I$, H\"older's inequality and the weight in \eqref{eq:Xnorm} give
\[
  \begin{aligned}
    \big\||b|^2d\big\|_{N(I)} &\le\|b\|_{Z(I)}^2\|d\|_{Q(I)},\\
    \ep^{-1/4}\big\||d|^3\big\|_{L^{4/3}_{t,x}(I)} &=\ep^{-1/4}\|d\|_{L^4_{t,x}(I)}^3 \le\ep^{-1}\|d\|_{X(I)}^3 .
  \end{aligned}
\]
Thus, with $s$ the endpoint of $I$ closer to zero, \eqref{eq:strichartz} yields
\begin{equation}\label{eq:stab-step}
  \|d\|_{X(I)}\le C\Big(D_\ep(d;s)+\|E\|_{N(I)}
       +\|b\|_{Z(I)}^2\|d\|_{Q(I)}+\ep^{-1}\|d\|_{X(I)}^3\Big).
\end{equation}
The weighted $L^4$ estimate controls the cubic term using only the energy
regularity of the velocity and the global $Z$ bound for the background $b$.

\smallskip
\noindent\emph{Step 2. Subdivision and choice of the threshold.}
Choose $\eta>0$ with $C\eta^2\le1/2$. By \eqref{eq:stab-hyp} each half-line splits
into at most $J_B=\lceil1+B^5\eta^{-5}\rceil$ intervals with $\|b\|_{Z(I)}\le\eta$.
Absorbing the linear term in \eqref{eq:stab-step} gives
\[
  \|d\|_{X(I)}\le C_1\big(D_\ep(d;s)+\|E\|_N\big)
      +C_1\ep^{-1}\|d\|_{X(I)}^3
\]
for an absolute constant $C_1\ge1$. Define the successive bounds by
\[
  R_0=1+\Gamma,\qquad R_{k+1}=2C_1(R_k+\Gamma).
\]
Choose $\ep_0=\ep_0(B,\Gamma)$ so that whenever $0<\ep\le\ep_0$,
\begin{equation}\label{eq:eps0}
  C_1R_{J_B}^2\ep^3\le1/4 .
\end{equation}

\smallskip
\noindent\emph{Step 3. Propagating the quadratic bound.}
Number the intervals on each half-line starting at $k=0$.
At the initial endpoint, \eqref{eq:stab-hyp} gives
\[
  D_\ep(d;0)\le\Gamma\ep^2\le R_0\ep^2 .
\]
Suppose $D_\ep(d;s)\le R_k\ep^2$ at the start of interval $I$.
For each bounded subinterval $I'\subset I$ starting at $s$, set $X_*=\|d\|_{X(I')}$.
Step~2 gives
\[
  X_*\le\tfrac12R_{k+1}\ep^2+C_1\ep^{-1}X_*^3 .
\]
Since $d\in C(H^1)\cap C^1(L^2)$ and $H^1\hookrightarrow L^{10/3}\cap L^4$,
$X_*$ varies continuously with the endpoint of $I'$.
Its initial value is at most $R_k\ep^2<R_{k+1}\ep^2$.

If $X_*$ ever reached $R_{k+1}\ep^2$, then \eqref{eq:eps0} would give the contradiction
\[
  R_{k+1}\ep^2\le
  \big(\tfrac12+C_1R_{k+1}^2\ep^3\big)R_{k+1}\ep^2 \le\tfrac34R_{k+1}\ep^2 .
\]
Thus $\|d\|_{X(I)}\le R_{k+1}\ep^2$, which also controls the next entry trace.

Iterating on both half-lines and summing the interval bounds yields
\[
  \|d\|_X\le4J_BR_{J_B}\ep^2 ,
\]
as claimed in \eqref{eq:stab}.
\end{proof}

\begin{proof}[{\bf Proof of Theorem \ref{thm:main}.}]
Let $M>0$ and let the data satisfy \eqref{eq:data}. Then $\|a\|_{H^2}\le M$. Let $h$ be the solution of \eqref{eq:h}, and let $z=e^{i\theta}h$, $P$, $c$ and $b$ be as in \eqref{eq:corrector}. Assume first that $0<\ep\le\ep_*(M)$.

\emph{Step 1: the real wave.} Since $z(0)=a$ and $z_t(0)=i\ep^{-2}a$, and since $a=\frac12(u_0-iu_1)$,
\[
P(0)=2\RE a=u_0,\qquad P_t(0)=-2\ep^{-2}\IM a=\ep^{-2}u_1 .
\]
Thus $(u-b)(0)=-c(0)$ and $(u-b)_t(0)=-c_t(0)$. The functions $u$ and $b$ belong to $C(\RR;H^1)\cap C^1(\RR;L^2)$ by Lemma~\ref{lem:cauchy}. By Lemma~\ref{lem:corrector}, the hypotheses \eqref{eq:stab-hyp} hold for $y=u$, $\cC(b)=b^3$ and $E=L_\ep b+b^3$, with $B,\Gamma\le C_M$. Lemma~\ref{lem:stab} gives $\|u-b\|_X\le C_M\ep^2$ for $\ep$ below a threshold depending only on $M$. Since $\sup_tD_\ep(f;t)\ge\|f\|_{L^\infty L^2}$, we can remove the corrector with \eqref{eq:corrector-est} and obtain
\begin{equation}\label{eq:real-part}
\|u-P\|_{L^\infty L^2}+\|u-P\|_Q\le C_M\ep^2 .
\end{equation}

\emph{Step 2: the profile velocity.} Let $\tilde z=e^{i\theta}v$, where $v$ solves \eqref{eq:SW} with the given velocity $v_1$. Both $\tilde z$ and $z$ solve $L_\ep w+3|w|^2w=0$. Their data differ only in the velocity, by $v_1$, so
\[
D_\ep(\tilde z-z;0)=\ep^2\|A^{-1/2}v_1\|_2\le M\ep^2 .
\]
The background satisfies $\|z\|_Z=\|h\|_Z\le K_M$ by \eqref{eq:uniform}, and its defect is zero. We apply Lemma~\ref{lem:stab} a second time, now with $\cC(b)=3|b|^2b$, $y=\tilde z$, $b=z$ and $E=0$. This gives
\begin{equation}\label{eq:velocity-part}
\|\tilde z-z\|_X\le C_M\ep^2 .
\end{equation}

\emph{Step 3: conclusion for small $\ep$.} Since $r=(u-P)-2\RE(\tilde z-z)$, the estimates \eqref{eq:real-part} and \eqref{eq:velocity-part} give \eqref{eq:main} and \eqref{eq:main-st} for $0<\ep\le\ep_M$. Here $\ep_M\le\ep_*(M)$ is the smallest of the thresholds above, and it depends only on $M$.

\emph{Step 4: the range $\ep_M<\ep\le1$.} We multiply the energy \eqref{eq:energy} by $\ep^2$. For $u$ (with $\lambda=1$) the initial value of $\ep^2E_{1,\ep}$ is
\[
\|u_1\|_2^2+\ep^2\|\nabla u_0\|_2^2+\|u_0\|_2^2+\tfrac{\ep^2}{2}\|u_0\|_4^4\le C_M .
\]
For $\tilde z$ (with $\lambda=3$) we use $\ep^2\tilde z_t(0)=ia+\ep^2v_1$, and obtain the bound $C_M$ in the same way. Since $\ep^2E_{\lambda,\ep}\ge\|\cdot\|_2^2$, energy conservation gives $\|u\|_{L^\infty L^2}+2\|\tilde z\|_{L^\infty L^2}\le C_M$. Hence $\sup_t\|r(t)\|_2\le C_M\le C_M\ep_M^{-2}\ep^2$ for $\ep_M<\ep\le1$. After enlarging $C_M$, \eqref{eq:main} holds for all $0<\ep\le1$.
\end{proof}

\section{The leading term of the error}\label{sec:sharp}

\begin{proof}[{\bf Proof of Theorem \ref{thm:sharp}.}]
With $(u_0,u_1,v_1)=(2a,0,0)$ and $a$ real, the profile has data $(a,0)$, so $v=h$ is the zero-velocity profile, and $r=u-P$ with $P=z+\bar z$, $z=e^{i\theta}h$. We use the fast time $\tau=t/\ep^2$ and put
\[
\mathcal U(\tau)=u(\ep^2\tau),\qquad\mathcal Z(\tau)=z(\ep^2\tau),\qquad\mathcal P=\mathcal Z+\bar{\mathcal Z}.
\]
With $A=A_\ep$, the equations become
\[
\mathcal U''+A^2\mathcal U=-\ep^2\mathcal U^3,\qquad\mathcal Z''+A^2\mathcal Z=-3\ep^2|\mathcal Z|^2\mathcal Z,
\]
with data $(\mathcal U,\mathcal U')(0)=(2a,0)$ and $(\mathcal Z,\mathcal Z')(0)=(a,ia)$.

\emph{Step 1: uniform bounds on $[0,T]$.} The operators $\cos(\tau A)$ and $A^{-1}\sin(\tau A)$ have norm at most one on $H^2$. Let $\mathcal X(\tau)$ be the sum of the running suprema of $\|\mathcal U\|_{H^2}$ and $\|\mathcal Z\|_{H^2}$ over $[0,\tau]$. The Duhamel formula and the algebra property of $H^2$ give $\mathcal X(\tau)\le C_a+C\ep^2T\mathcal X(\tau)^3$ for $\tau\le T$. By continuity, $\mathcal X\le2C_a$ on $[0,T]$ for all $\ep$ with $16C\ep^2TC_a^2\le1$. Moreover, $\cos(\tau A)\to\cos\tau$ and $A^{-1}\sin(\tau A)\to\sin\tau$ strongly on $H^2$, uniformly for $\tau\in[0,T]$, by dominated convergence. Hence
\[
\mathcal U\to2a\cos\tau,\qquad\mathcal Z\to e^{i\tau}a\qquad\text{in }C([0,T];H^2).
\]

\emph{Step 2: the error equation.} Rewritten in the variable $\tau$, the identity \eqref{eq:P-defect} reads $\mathcal P''+A^2\mathcal P+\ep^2\mathcal P^3=\ep^2(\mathcal Z^3+\bar{\mathcal Z}^3)$. Since $a$ is real, the difference $\mathcal U-\mathcal P$ has zero data. Therefore
\[
\frac{\mathcal U(\tau)-\mathcal P(\tau)}{\ep^2}=-\int_0^\tau\frac{\sin((\tau-s)A)}{A}\Big[\mathcal U^3-\mathcal P^3+\mathcal Z^3+\bar{\mathcal Z}^3\Big](s)\dd s .
\]
By Step 1, the bracket converges in $C([0,T];L^2)$ to $0+2a^3\cos(3s)$. Since the operator norm of $A^{-1}\sin((\tau-s)A)$ on $L^2$ is at most one, and since it converges strongly on the fixed function $a^3$, we obtain uniformly on $[0,T]$
\[
\frac{\mathcal U(\tau)-\mathcal P(\tau)}{\ep^2}\longrightarrow-2a^3\int_0^\tau\sin(\tau-s)\cos(3s)\dd s=a^3g(\tau),
\]
where $g$ solves $g''+g=-2\cos(3\tau)$ with $g(0)=g'(0)=0$. Hence $g(\tau)=\frac14(\cos(3\tau)-\cos\tau)$. This proves \eqref{eq:sharp}. At $\tau=\pi/3$ we have $g(\pi/3)=-\frac38$, which gives the last claim.
\end{proof}

\begin{rema}[Concluding remarks]
(i) The proof of Theorem~\ref{thm:main} reduces the uniform error estimate to a single uniform spacetime bound, namely Theorem~\ref{thm:profile}. Once this bound is known, every other step is quantitative and explicit in $M$. An explicit value of the threshold $\ep_*(M)$ would require a quantitative replacement for the compactness argument in Proposition~\ref{prop:uniform}.

(ii) The regularity $H^2$ of $(u_0,u_1)$ enters through the bound on $\ep^2h_{tt}(0)=\Delta a-3|a|^2a$ in $L^2$, and through the profile decomposition in $H^2$. Whether the uniform quadratic error holds under weaker regularity, as for the NLS profile in \cite{lw}, is left open.

(iii) The approach requires the limiting Schr\"odinger equation to satisfy global spacetime bounds that are linear in the size of the profile and uniform in the matching time. It would be interesting to extend the method to higher-order expansions as in \cite{swz}, to complex Klein--Gordon data and the coupled NLS systems of \cite{mn02,jy}, or to focusing nonlinearities below the ground state.
\end{rema}

\vspace{0.5cm}

\noindent\textbf{Conflict Of Interest Statement.}
On behalf of all authors, the corresponding author states that there is no conflict of interest.

\vspace{0.5cm}

\noindent\textbf{Data Availability Statement.}
Data sharing is not applicable to this article as no new data were created or analyzed in this study.

\vspace{0.5cm}

\noindent\textbf{Declaration on the use of AI.}
This project was motivated by an open question from a talk by Professor Yifei Wu on June 12, 2025 (cf.\ \cite[Remark 1.3]{lw}). The authors worked continuously on this problem throughout this past year, and the main ideas for the proof of Theorem~\ref{thm:main} had already been discussed earlier in 2026. These include combining a linear profile decomposition with the scattering bounds of the limiting cubic NLS via a forced linear equation to derive a uniform global $L^5_{t,x}$ estimate for the zero-velocity profile, and closing the perturbation argument in a Strichartz space equipped with the weighted norm $\ep^{1/4}\|\cdot\|_{L^4_{t,x}}$. The authors used OpenAI GPT Astra in the writing of the paper and for related computational verification. The authors have checked the mathematical results and proofs in the paper and take full responsibility for its content.


\end{document}